\documentclass{amsart}

\newtheorem{theorem}{Theorem}[section]
\newtheorem{lemma}[theorem]{Lemma}
\newtheorem{corollary}[theorem]{Corollary}

\theoremstyle{definition}
\newtheorem{definition}[theorem]{Definition}

\newtheorem{proposition}[theorem]{Proposition}
\newtheorem{remark}[theorem]{Remark}

\numberwithin{equation}{section}

\usepackage{geometry}
\begin{document}
	
\title[]{Lichnerowicz estimates and Vaisman rigidity on \\
	compact Hermitian surfaces}
	
\author[]{Jieming Yang}
	
\address{Department of mathematics, Wenzhou University, Zhejiang, China}
\email{20230120@wzu.edu.cn}
	
	
	
\thanks{The author thanks Professor Jixiang Fu.}
	
\date{}
	
\begin{abstract}
We extend the K\"ahler Lichnerowicz estimate to compact Hermitian manifolds under a lower bound on the first Chern-Ricci form. On compact complex surfaces admitting no K\"ahler metrics, we establish Vaisman rigidity under a semipositivity condition involving the Gauduchon-Ricci curvature and torsion. We determine the sharp parameter range in which this condition, a lower bound on the curvature trace and an upper bound on the length of the Albanese circle yield the same eigenvalue estimate. For the Chern connection, deformations of Hopf metrics and their cyclic covers show that both rigidity and the estimate can fail under the corresponding corrected curvature bounds.
\end{abstract}
	
\maketitle
	
\section{Introduction}

Let $(X,\omega)$ be a compact connected Hermitian manifold of $\dim_{\mathbb{C}}X=n\geq2$. Denote by $\nabla$ and $\nabla^{\mathrm{B}}$ the
Chern and Bismut connections \cite{Bismut}, respectively. We use Gauduchon's family of Hermitian connections \cite{Gauduchon97}:
\[
\nabla^t=(1-t)\nabla+t\nabla^{\mathrm B},\quad t\in\mathbb R.
\]
Thus $\nabla^0=\nabla$, $\nabla^1=\nabla^{\mathrm B}$, and $\nabla^{1/2}$ is the orthogonal projection of the complexified Levi-Civita connection onto $T^{1,0}X$.

Let $\rho_\nabla$ be the first Chern-Ricci form and let $\lambda_1$ be the first positive eigenvalue of the Laplace-Beltrami operator
\[
\Delta_{\mathrm d}=\mathrm d^*\mathrm d
\]
acting on functions.

On a compact connected Riemannian manifold of real dimension $m\geq2$, the Lichnerowicz estimate \cite{L1} gives $\lambda_1\geq\frac{m}{m-1}\,\epsilon$ whenever $\operatorname{Ric}(g)\geq\epsilon\,g$ for some $\epsilon>0$. Obata \cite{O} characterized the equality. On a compact K\"ahler manifold, the bound on the Ricci form $\rho_\nabla\geq\epsilon\,\omega$ gives $\lambda_1\geq2\,\epsilon$ \cite[Theorem 6.14]{Ballmann}. See also the introduction of \cite{GKY}.

When $\rho_\nabla=\epsilon\,\omega$, the equality holds if and only if $X$ admits a nonzero holomorphic vector field \cite[Theorems 6.16 and 7.43]{Ballmann}, a link with the classical work of Lichnerowicz, Matsushima and Yano \cite{L2,M,Y}.

Futaki's weighted eigenvalue estimate allows us to retain the constant $2$ without assuming that $\omega$ is closed. For the estimate and its equality case, see \cite[Proposition 4.1]{F1} and \cite[Proposition 3.1]{FMS}.

Indeed, if $\rho_{\nabla}>0$, then $\tilde{\omega}=\rho_{\nabla}$ is a K\"ahler metric. The function $F=\log\frac{\det\omega}{\det\tilde{\omega}}$ satisfies
\[
\rho_{\tilde{\nabla}}-\tilde{\omega}
=\sqrt{-1}\,\partial\bar{\partial}F,\quad
e^F\tilde{\omega}^n=\omega^n.
\]
Thus Futaki's weighted estimate for $\tilde{\omega}$ uses the volume form of the original metric. Comparing the two inverse metrics gives the following result.

\begin{theorem}\label{12121}
Let $(X,\omega)$ be a compact connected Hermitian manifold. If
\begin{equation}\label{12122}
\rho_{\nabla}\geq\epsilon\,\omega
\end{equation}
for some constant $\epsilon>0$, then
\begin{equation}\label{12123}
\lambda_1\geq2\,\epsilon.
\end{equation}
Moreover, the equality in \eqref{12123} holds  if and only if there exists a nonconstant real-valued smooth function $u$ such that the (1,0)-vector field $v$ defined by
\[
\iota_v\omega=\sqrt{-1}\,\bar{\partial}u
\]
is holomorphic and satisfies
\[
\iota_v\rho_{\nabla}
=\epsilon\,\sqrt{-1}\,\bar{\partial}u.
\]
In this case, every real first eigenfunction satisfies the above conditions.
\end{theorem}

Denote $\tau=\Lambda_\omega\partial\omega$ to be the Gauduchon torsion (1,0)-form. A Hermitian metric is called Gauduchon if $\partial^{*}\tau=0$ \cite{Gauduchon84}. Let $\kappa_{\nabla^t}$ be the second Ricci form of $\nabla^t$.

For comparison, Zhang \cite[Theorem 1.1]{LZhang} established a Lichnerowicz-Obata type estimate on complete balanced Hermitian manifolds under a positive lower bound on the fourth Ricci curvature of the Bismut connection (see \cite[(2.20)]{LZhang}). On a complex surface every balanced metric is K\"ahler.

On a Gauduchon surface, \eqref{12144} with $t=1$ shows that \eqref{12137} is equivalent to \eqref{12122}. We prove that the equality in the eigenvalue estimate then forces the given metric to be K\"ahler.

\begin{theorem}\label{12136}
Let $\omega$ be a non-K\"ahler Gauduchon metric on a compact connected complex surface $X$. If
\begin{equation}\label{12137}
\kappa_{\nabla^{\mathrm{B}}}
\geq\epsilon\,\omega-2\left(\mid\!\tau\!\mid^{2}\omega-\sqrt{-1}\,\tau\wedge\bar{\tau}\right)
\end{equation}
for some constant $\epsilon>0$, then $\lambda_1>2\,\epsilon$. In particular, if
\begin{equation}\label{12138}
\kappa_{\nabla^{\mathrm{B}}}
\geq\epsilon\,\omega+c\,\sqrt{-1}\,\tau\wedge\bar{\tau}
\end{equation}
for some constants $\epsilon>0$ and $c\geq0$, then $\lambda_1>2\,\epsilon$. Moreover, the lower bound $c\geq0$ is optimal. For every $c<0$, condition \eqref{12138} does not imply any uniform positive lower bound for $\frac{\lambda_1}{\epsilon}$.
\end{theorem}

Although the metric in Theorem \ref{12136} is non-K\"ahler, the positive form $\rho_\nabla$ gives a K\"ahler metric on $X$. We therefore examine how far the first and second Ricci forms of other Gauduchon connections can control $\lambda_1$ on surfaces admitting no K\"ahler metrics.

\begin{proposition}\label{12141}
Let $X$ be a compact connected complex surface.
\begin{enumerate}
\item For every fixed $t\in\mathbb{R}$, $X$ admits a non-K\"ahler Gauduchon metric $\omega$ with positive $\rho_{\nabla^t}$ if and only if $X$ is a del Pezzo surface.
		
\item Suppose that $t^2+2t-1\geq0$. For every fixed $c\geq(t-1)^2$, $X$ admits a non-K\"ahler Gauduchon metric $\omega$ satisfying
\begin{equation}\label{12142}
\kappa_{\nabla^t}\geq\epsilon\,\omega+c\,\sqrt{-1}\,\tau\wedge\bar{\tau}
\end{equation}
for some constant $\epsilon>0$ if and only if $X$ is a del Pezzo surface.
		
\item For every fixed $t\in\mathbb{R}$ and $c<(t-1)^2$, there exists a sequence of scalar Hopf surfaces $\left\{\left(X_m,\omega(m)\right)\right\}_{m\in\mathbb Z_{+}}$ endowed with non-K\"ahler Gauduchon metrics satisfying \eqref{12142} for some constant $\epsilon>0$ independent of $m$, such that
\[
\lim_{m\rightarrow+\infty}\lambda_1\left(X_m,\omega(m)\right)=0.
\]
\end{enumerate}
\end{proposition}

On such surfaces, Proposition \ref{12141} (1) rules out a positive first Ricci form for any Gauduchon connection of a Gauduchon metric. If $t^2+2t-1\geq0$, part (2) shows that \eqref{12142} with $c\geq(t-1)^2$ forces $X$ to be del Pezzo. For every real $t$ and $c<(t-1)^2$, part (3) allows $\lambda_1$ to tend to zero with $\epsilon$ fixed.

At the critical coefficient $c=(t-1)^2$, identity \eqref{12144} on a Gauduchon surface gives
\[
\kappa_{\nabla^t}-(t-1)^2\sqrt{-1}\,\tau\wedge\bar\tau
=\rho_{\nabla^{1-t}}
-\left(t^2+2t-1\right)\left(\mid\!\tau\!\mid^2\omega-\sqrt{-1}\,\tau\wedge\bar\tau\right).
\]
Allowing the two parameters to vary independently, we set
\begin{equation}\label{12147}
\varrho_{s,\mu}
=\rho_{\nabla^s}+\mu\left(\mid\!\tau\!\mid^2\omega
-\sqrt{-1}\,\tau\wedge\bar{\tau}\right).
\end{equation}
The bounds
\[
\varrho_{s,\mu}\geq0, \quad \Lambda_\omega\varrho_{s,\mu}\geq\epsilon>0,
\]
allow one complex direction to lie in the kernel. The Hopf examples at the end of Section \ref{11073} show that these two conditions alone never suffice for \eqref{12123}. On surfaces admitting no K\"ahler metrics, semipositivity alone already forces the Lee form to be parallel for a range of parameters.

On a complex surface, the Lee form is $\tau+\bar\tau$. A Hermitian metric $\omega$ is locally conformal K\"ahler if
\[
\mathrm{d}(\tau+\bar{\tau})=0.
\]
Following \cite{Vaisman}, we call such a metric Vaisman if $\tau\not\equiv0$ and
\[
\nabla^{\mathrm{LC}}(\tau+\bar\tau)=0,
\]
where $\nabla^{\mathrm{LC}}$ is the complexified Levi-Civita connection of $\omega$.

\begin{theorem}\label{121412}
Let $\omega$ be a Gauduchon metric on a compact connected complex surface $X$ admitting no K\"ahler metrics. Fix $(s,\mu)\in\left(\mathbb{R}\setminus\{0\}\right)\times\mathbb{R}$ satisfying
\begin{equation}\label{12165}
\begin{cases}
\mu\leq\frac{2s^2}{s+1}, & s>0,\\
\mu<2s, & s<0.
\end{cases}
\end{equation}
If $\varrho_{s,\mu}\geq0$, then $\omega$ is Vaisman, $b_1(X)=1$, and $X$ admits a finite unramified holomorphic cover by a diagonal primary Hopf surface.
\end{theorem}

For $(s,\mu)=(1,0)$, the rigidity in Theorem \ref{121412} also follows from the work of Alexandrov and Ivanov. In real dimension four the (1,1)-part of the Bismut-Ricci form corresponds to the symmetric Ricci tensor of the canonical Weyl connection \cite[Lemma 4.4 (b)]{AI01}. Here the Weyl structure is non-exact and $b_1(X)$ is odd, so \cite[Theorem 1.1(b) and Corollary 1.2 (ii)]{AI03} apply. This also covers $s=1$ and $\mu\leq0$, since then $\rho_{\nabla^1}\geq\varrho_{1,\mu}$.

By \eqref{10111} and \eqref{11293}, we have
\begin{equation}\label{12231}
\Lambda_\omega\varrho_{s,\mu}=\Lambda_\omega\rho_{\nabla^{s-\mu/2}}.
\end{equation}
Under \eqref{12165} we have $s-\mu/2>0$. Hence \cite[Theorem 6.1]{WY25} also gives Kodaira dimension $-\infty$, since a conformally balanced surface admits a K\"ahler metric. See also \cite[Theorem 6.4]{WY25} for the Ricci-flat case. Our result gives parallelism of the Lee form of the given metric, including for negative connection parameters.

Theorem \ref{121412} shows that, under its hypotheses, the Lee form is parallel and spans the space of real harmonic 1-forms. This suggests examining the role of its periods in the Lichnerowicz estimate.

For $b_1(X)>0$, let $\eta$ denote the harmonic representative of $\xi\in H^1(X,\mathbb Z)$. Define $\mathfrak p>0$ by
\begin{equation}\label{12146}
\mathfrak{p}^2
=\frac{4\pi^2}{\int_X\omega^{2}}\min_{\xi\in\left(H^1\left(X;\mathbb{Z}\right)\setminus\{0\}\right)}\int_X\mid\!\eta\!\mid^2\omega^{2},
\end{equation}
With the volume-normalized $L^2$ inner product on harmonic 1-forms, $\mathfrak p^2$ is the first positive eigenvalue of the Riemannian Albanese torus.

Under the hypotheses of Theorem \ref{121412}, we obtain from \eqref{12165} and \eqref{12231} that
\[
s-\mu/2>0,\quad
\Lambda_\omega\rho_{\nabla^{s-\mu/2}}
=\Lambda_\omega\varrho_{s,\mu}\geq0.
\]
Since every balanced metric on a complex surface is K\"ahler, $\omega$ cannot be conformally balanced. It follows from \cite[Theorem 6.1]{WY25} that the Kodaira dimension of $X$ is $-\infty$. See also \cite[Theorem 6.4]{WY25} for the case $\rho_{\nabla^t}=0$ for some $t>0$.

Theorem \ref{121412} further shows that the Lee form is parallel and spans the space of real harmonic 1-forms. In particular, the Riemannian Albanese torus of $X$ is a circle of length $\frac{2\pi}{\mathfrak p}$.

Integrating the unit Lee form modulo its periods gives a Riemannian submersion onto this circle with totally geodesic fibers. Its first eigenfunctions lift to eigenfunctions on $X$ with eigenvalue $\mathfrak p^2$.
In particular,
\[
\lambda_1(X,\omega)\leq\mathfrak p^2.
\]
Thus $\mathfrak p^2\geq2\,\epsilon$ is necessary for \eqref{12123}. We return to the geometry of this condition in Section \ref{12013} (see \eqref{12188}).

The following theorem determines the precise range of parameters for which this necessary condition is also sufficient under the two curvature bounds.

\begin{theorem}\label{12148}
Fix $(s,\mu)\in\left(\mathbb{R}\setminus\{0\}\right)\times\mathbb{R}$ satisfying \eqref{12165}. The following statements are equivalent.
\begin{enumerate}
\item For every compact connected complex surface $X$ admitting no K\"ahler metrics, every Gauduchon metric $\omega$ on $X$ and every $\epsilon>0$, the conditions
\begin{equation}\label{12149}
\varrho_{s,\mu}\geq0,\quad
\Lambda_\omega\varrho_{s,\mu}\geq\epsilon,\quad
\mathfrak{p}^2\geq2\epsilon
\end{equation}
imply \eqref{12123}.

\item $4(2s-\mu)\geq9$.
\end{enumerate}
\end{theorem}

For every fixed $\mu<0$, condition \eqref{12165} holds for all sufficiently small nonzero $s$. What happens at $s=0$? By \eqref{12231}, we have $\Lambda_\omega\varrho_{0,\mu}=\Lambda_\omega\rho_{\nabla^{-\mu/2}}$. For a Vaisman metric the forms themselves agree, so Theorem \ref{12148} applies with $\left(-\mu/2,\,0\right)$ when $\mu\leq-9/4$.

In Section \ref{12107}, we deform Vaisman metrics while preserving every $\varrho_{0,\mu}$ and its trace. The deformed Lee forms are no longer closed. On suitable cyclic covers, even the three conditions in \eqref{12149} fail to imply \eqref{12123} at $s=0$, including when $\mu\leq-9/4$. For $\mu<0$, the classification of the underlying surface nevertheless persists. We also characterize the metrics for which the Lee form is parallel.

\begin{theorem}\label{12211}
Let $\omega$ be a Gauduchon metric on a compact connected complex surface $X$ admitting no K\"ahler metrics. Suppose that $\varrho_{0,\mu}\geq0$ for some $\mu<0$. Then $b_1(X)=1$ and $X$ admits a finite unramified holomorphic cover by a diagonal primary Hopf surface.
	
Moreover, the following statements are equivalent.
\begin{enumerate}
\item $\omega$ is Vaisman.
		
\item $\mathrm{d}(\tau+\bar{\tau})=0$.
		
\item $\partial\tau=0$.
		
\item $\varrho_{s,\nu}\geq0$ for some $(s,\nu)\in\left(\mathbb{R}\setminus\{0\}\right) \times\mathbb{R}$.
\end{enumerate}
\end{theorem}

In particular, under the hypotheses of Theorem \ref{12211}, $\omega$ is Vaisman if and only if $\rho_{\nabla^{-\mu/2}}\geq0$.

The paper is organized as follows. In section \ref{11072}, we recall some basic facts about Gauduchon connections and establish an integral identity which will be used throughout the paper. In section \ref{11073}, we prove Theorems \ref{12121} and \ref{12136} and Proposition \ref{12141}. In section \ref{12151}, we combine an integral estimate for the torsion with a Chern number identity to prove Theorem \ref{121412}. In section \ref{12013}, we explain the geometric meaning of the period condition in \eqref{12149} in terms of the Riemannian Albanese torus and prove Theorem \ref{12148}. In section \ref{12107}, we prove Theorem \ref{12211} and construct examples on Hopf surfaces showing that the restriction $s\neq0$ in Theorems \ref{121412} and \ref{12148} is essential.

\section{Preliminaries}\label{11072}
In this section, we fix our conventions for the Gauduchon connections and their two Ricci forms. We then derive a useful identity.

Let $X$ be a complex manifold with $\dim_{\mathbb{C}}X=n\geq2$. Let
\[
\omega=\sqrt{-1}\,g_{i\bar{j}}\,\mathrm{d}z^{i}\wedge\mathrm{d}\bar{z}^{j}
\]
be a Hermitian metric on $X$.

Let $\nabla$ be the Chern connection of $\omega$. We write its Christoffel symbols and the complex Laplacian as
\[
\Gamma^{p}_{ik}=g^{p\bar{j}}\partial_{k}g_{i\bar{j}},\quad
\Delta=\sqrt{-1}\Lambda_{\omega}\partial\bar{\partial}.
\]
We reserve $\Delta_{\mathrm d}=\mathrm d^*\mathrm d$ for the Laplace-Beltrami operator on functions.
	
The Chern connection $\nabla$ is the unique Hermitian connection satisfying $\nabla^{0,1}=\bar\partial$. Locally, it is given by
\[
\nabla_{k}\left(\tfrac{\partial}{\partial z^{i}}\right)
=\Gamma^{p}_{ik}\tfrac{\partial}{\partial z^{p}}, \quad
\nabla_{\bar{l}}\left(\tfrac{\partial}{\partial z^{i}}\right)=0,
\]
where $\nabla_{k}=\nabla_{\tfrac{\partial}{\partial z^{k}}}$ and $\nabla_{\bar{l}}=\nabla_{\tfrac{\partial}{\partial\bar{z}^{l}}}$ denote the covariant derivatives of $\nabla$ along the vector fields $\tfrac{\partial}{\partial z^{k}}$ and $\tfrac{\partial}{\partial\bar{z}^{l}}$. In the calculations below, we use $\nabla$ as the reference connection for the Gauduchon family $\left\{\nabla^t\right\}_{t\in\mathbb{R}}$.
	
For every $\theta=\theta_{\bar{l}}\mathrm{d}\bar{z}^{l}\in\mathcal{A}^{0,1}(X)$, we have
\[
\partial_{k}\theta_{\bar{l}}=\nabla_{k}\theta_{\bar{l}},\quad \partial_{\bar{l}}\bar{\theta}_{\bar{k}}=\nabla_{\bar{l}}\bar{\theta}_{\bar{k}}.
\]
These terms may be used interchangeably.
	
The torsion tensor of $\nabla$ is
\[
T=T_{ki\bar{j}}\mathrm{d}z^{k}\otimes\mathrm{d}z^{i}\otimes\mathrm{d}\bar{z}^{j},
\]
where
\begin{equation}\label{11033}
		T_{ki\bar{j}}=\partial_{k}g_{i\bar{j}}-\partial_{i}g_{k\bar{j}}.
\end{equation}
Denote
\[
T^{p}_{ki}=g^{p\bar{j}}T_{ki\bar{j}}=\Gamma^{p}_{ik}-\Gamma^{p}_{ki}
\]
and
\[
T_{k}=T^{i}_{ki}=g^{i\bar{j}}T_{ki\bar{j}}.
\]
Then the torsion (1,0)-form is
\[
\tau=\Lambda_{\omega}\partial\omega=T_{k}\mathrm{d}z^{k}.
\]

Every Hermitian metric satisfies
\begin{equation}\label{06041}
	\partial\omega^{n-1}=\tau\wedge\omega^{n-1},
\end{equation}
which implies
\[
\sqrt{-1}\,\partial\bar\partial\omega^{n-1}
=\sqrt{-1}\,\left(\partial\bar\tau+\tau\wedge\bar\tau\right)\wedge\omega^{n-1}
=\frac{1}{n}\left(g^{k\bar l}\nabla_k\bar T_l+\mid\!\tau\!\mid^2\right)\omega^n.
\]
The left-hand side is real. Hence
\[
g^{k\bar l}\nabla_k\bar T_l=g^{k\bar l}\nabla_{\bar l}T_k,
\]
and $\omega$ is Gauduchon (e.g., Chap. 7 in \cite{LT}) if and only if
\begin{equation}\label{10111}
0=g^{k\bar{l}}\nabla_{\bar{l}}T_{k}+\mid\!\tau\!\mid^{2}.
\end{equation}
Here the inner product is defined in the standard way: $\mid\!\tau\!\mid^{2}=g^{k\bar{l}}T_{k}\bar{T}_{l}$. Moreover, we denote the norms of the tensors $\mathcal{S}_{i}$, $\mathcal{S}_{i\bar{j}}$ by
\[
\mid\!\mathcal{S}_{i\bar{l}}\!\mid^2=g^{i\bar j}g^{k\bar l}\mathcal{S}_{i\bar{l}}\bar{\mathcal{S}}_{j\bar{k}}, \quad
\mid\!\nabla_{k}\mathcal{S}_{i}\!\mid^2
=g^{i\bar j}g^{k\bar l}\nabla_{k}\mathcal{S}_{i}\nabla_{\bar{l}}\bar{\mathcal{S}}_{j}.
\]

For $n=2$, we obtain from \eqref{11033} and \eqref{06041} that
\begin{equation}\label{11034}
T_{ki\bar{j}}=T_{k}g_{i\bar{j}}-T_{i}g_{k\bar{j}},
\end{equation}
which implies
\begin{equation}\label{11272}
\begin{split}
\nabla_k\mathcal{S}_{i}-\nabla_i\mathcal{S}_{k}
&=\partial_k\mathcal{S}_{i}-\partial_i\mathcal{S}_{k}+\mathcal{S}_{k}T_i-\mathcal{S}_{i}T_k,\\
\nabla_{\bar l}\mathcal{S}_{i\bar{j}}-\nabla_{\bar j}\mathcal{S}_{i\bar{l}}
&=\partial_{\bar l}\mathcal{S}_{i\bar{j}}-\partial_{\bar j}\mathcal{S}_{i\bar{l}}+\mathcal{S}_{i\bar{l}}\bar{T}_{j}-\mathcal{S}_{i\bar{j}}\bar{T}_{l}.
\end{split}
\end{equation}
	
Integration by parts will be used. Let $(X, \omega)$ be a compact Hermitian manifold. For $\theta=\theta_{\bar{l}}\mathrm{d}\bar{z}^{l}\in\mathcal{A}^{0,1}(X)$, we obtain from \eqref{06041} that
\[
\begin{split}
0
& = n\int_{X}\sqrt{-1}\mathrm{d}\left(\left(\theta-\bar{\theta}\right)\wedge\omega^{n-1}\right)\\
& = n\int_{X}\sqrt{-1}\left(\partial\theta-\bar{\partial}\bar{\theta}+\tau\wedge\theta+\bar{\theta}\wedge\bar{\tau}\right)\wedge\omega^{n-1}\\
& = \int_{X}2\operatorname{Re}\left(g^{k\bar{l}}\left(\nabla_{k}\theta_{\bar{l}}+T_{k}\theta_{\bar{l}}\right)\right)\omega^{n}.
	\end{split}
\]
For simplicity, we may omit the volume form $\tfrac{\omega^{n}}{n!}$ for integration of functions, hereafter.
	
Let $(X, \omega)$ be a Hermitian manidfold. The curvature $R_{\nabla}$ of $\nabla$ is
\[
R_{\nabla}=\nabla\circ\nabla\in\mathcal{A}^{1,1}\left(\mathrm{End}\left(T^{1,0}X\right)\right).
\]
Locally, we calculate
\[
R_{\nabla}=\bar{\partial}\left(\partial gg^{-1}\right)^{T}
=R^{p}_{ik\bar{l}}\,\mathrm{d}z^{k}\wedge\mathrm{d}\bar{z}^{l}\otimes\mathrm{d}z^{i}\otimes\tfrac{\partial}{\partial z^{p}},
\]
where (e.g., Chap. 1 in \cite{Kobayashi})
\[
R^{p}_{ik\bar{l}}=g^{p\bar{j}}\left(-\partial_{\bar{l}}\partial_{k}g_{i\bar{j}}+g^{m\bar{n}}\partial_{\bar{l}}g_{m\bar{j}}\partial_{k}g_{i\bar{n}}\right).
\]
Denote
\[
R_{i\bar{j}k\bar{l}}=g_{p\bar{j}}R^{p}_{ik\bar{l}}.
\]
The following Bianchi type identities are well-known (e.g., \cite{SW}):
\[
\begin{split}
R_{i\bar{j}k\bar{l}}-R_{k\bar{j}i\bar{l}}
&=\nabla_{\bar{l}}T_{ik\bar{j}}, \\
R_{i\bar{j}k\bar{l}}-R_{k\bar{l}i\bar{j}}
&=\nabla_{\bar{j}}T_{ik\bar{l}}+\nabla_{k}\bar{T}_{jl\bar{i}}.
\end{split}
\]
	
The first and second Ricci curvatures of $\nabla$ are (e.g., Chap. 1 in  \cite{Kobayashi})
\[
R_{i\bar{j}}=g^{k\bar{l}}R_{k\bar{l}i\bar{j}}, \quad 
K_{i\bar{j}}=g^{k\bar{l}}R_{i\bar{j}k\bar{l}}.
\]
To each of these, we can associate a real (1, 1)-form
\[
\rho_{\nabla}=\sqrt{-1}\,R_{i\bar{j}}\,\mathrm{d}z^{i}\wedge\mathrm{d}\bar{z}^{j},
\quad
\kappa_{\nabla}=\sqrt{-1}\,K_{i\bar{j}}\,\mathrm{d}z^{i}\wedge\mathrm{d}\bar{z}^{j}.
\]

The Bismut connection $\nabla^{B}$ is given in \cite{Bismut}:
\[
\nabla^{B}_{k}\left(\tfrac{\partial}{\partial z^{i}}\right)
=\Gamma^{p}_{ki}\tfrac{\partial}{\partial z^{p}},\quad
\nabla^{B}_{\bar{l}}\left(\tfrac{\partial}{\partial z^{i}}\right)
=g^{p\bar{q}}\bar{T}_{lq\bar{i}}\tfrac{\partial}{\partial z^{p}}.
\]
Then for $t\in\mathbb{R}$, the Gauduchon connection $\nabla^{t}$ is given in \cite{Gauduchon97}:
\[
\nabla^{t}_{k}\left(\tfrac{\partial}{\partial z^{i}}\right)	=\left((1-t)\Gamma^{p}_{ik}+t\,\Gamma^{p}_{ki}\right)\tfrac{\partial}{\partial z^{p}},\quad
\nabla^{t}_{\bar{l}}\left(\tfrac{\partial}{\partial z^{i}}\right)
=t\,g^{p\bar{q}}\bar{T}_{lq\bar{i}}\tfrac{\partial}{\partial z^{p}}.
\]

The curvature $F^{t}$ of $\nabla^{t}$ is
\[
F^{t}= \left(\tfrac{1}{2}\,F^{p}_{imk}\,\mathrm{d}z^{m}\wedge\mathrm{d}z^{k}+\tfrac{1}{2}\,F^{p}_{i\bar{n}\bar{l}}\,\mathrm{d}\bar{z}^{n}\wedge\mathrm{d}\bar{z}^{l}
+F^{p}_{ik\bar{l}}\,\mathrm{d}z^{k}\wedge\mathrm{d}\bar{z}^{l}\right)\otimes\tfrac{\partial}{\partial z^{p}}\otimes\mathrm{d}z^{i}.
\]
With the vector index written first and the two curvature directions last, the (1,1)-components are given by \cite[Theorem A.2]{WY25} as follows:
\[
F^{p}_{ik\bar{l}}= R^{p}_{ik\bar{l}}+t\,g^{p\bar{j}}\left(\nabla_{\bar{l}}T_{ki\bar{j}}+\nabla_{k}\bar{T}_{lj\bar{i}}\right) +t^{2}\,g^{p\bar{j}}g^{m\bar{n}}\left(T_{ki\bar{n}}\bar{T}_{lj\bar{m}}-T_{mk\bar{j}}\bar{T}_{nl\bar{i}}\right).
\]
Then we have
\begin{equation}\label{11271}
F^{t}_{i\bar{j}k\bar{l}}
=g_{p\bar{j}}F^{p}_{ik\bar{l}}
=R_{i\bar{j}k\bar{l}}+t\,\left(\nabla_{\bar{l}}T_{ki\bar{j}}+\nabla_{k}\bar{T}_{lj\bar{i}}\right) +t^{2}\,g^{p\bar{q}}\left(T_{ki\bar{q}}\bar{T}_{lj\bar{p}}-T_{pk\bar{j}}\bar{T}_{ql\bar{i}}\right).
\end{equation}

Denote
\[
F^{1}_{i\bar{j}}=g^{k\bar{l}}F^{t}_{k\bar{l}i\bar{j}}, \quad
F^{2}_{i\bar{j}}=g^{k\bar{l}}F^{t}_{i\bar{j}k\bar{l}}.
\]
We obtain from \eqref{11271} that
\begin{equation}\label{11293}
\begin{split}
F^{1}_{i\bar{j}}=g^{k\bar{l}}F^{t}_{k\bar{l}i\bar{j}}
&=R_{i\bar{j}}+t\,\left(\nabla_{\bar{j}}T_{i}+\nabla_{i}\bar{T}_{j}\right),\\
F^{2}_{i\bar{j}}=g^{k\bar{l}}F^{t}_{i\bar{j}k\bar{l}}
&= K_{i\bar{j}}
+t\,g^{k\bar{l}}\left(\nabla_{\bar{l}}T_{ki\bar{j}}+\nabla_{k}\bar{T}_{lj\bar{i}}\right)
+t^{2}\,g^{k\bar{l}}g^{p\bar{q}}\left(T_{ki\bar{q}}\bar{T}_{lj\bar{p}}-T_{pk\bar{j}}\bar{T}_{ql\bar{i}}\right).
\end{split}
\end{equation}
	
\begin{definition}\label{10112}
Let $(X, \omega)$ be a Hermitian manifold. Fix $t\in\mathbb R$. The first and second Gauduchon-Ricci curvature (1,1)-forms of $\nabla^t$ are given, respectively, by
\[
\rho_{\nabla^{t}}=\sqrt{-1}\,F^{1}_{i\bar{j}}\,\mathrm{d}z^{i}\wedge\mathrm{d}\bar{z}^{j},\quad
\kappa_{\nabla^{t}}=\sqrt{-1}\,F^{2}_{i\bar{j}}\,\mathrm{d}z^{i}\wedge\mathrm{d}\bar{z}^{j}.
\]
\end{definition}

On a Gauduchon surface, the torsion and curvature identities above, in particular \eqref{10111}, \eqref{11034} and \eqref{11293}, together with Definition \ref{10112}, give
\begin{equation}\label{12144}
\begin{split}
\kappa_{\nabla^t}
&=\rho_{\nabla^{1-t}}-\left(t^2+2t-1\right)\left(\mid\!\tau\!\mid^2\omega-\sqrt{-1}\,\tau\wedge\bar{\tau}\right)\\
&\quad+(t-1)^2\,\sqrt{-1}\,\tau\wedge\bar{\tau}.
\end{split}
\end{equation}

We conclude this section with an integral identity which will be used in the sequel.
\begin{lemma}\label{12152}
Let $(X,\omega)$ be a compact Hermitian manifold. For every smooth vector field $v=v^i\tfrac{\partial}{\partial z^i}$ and every $s\in\mathbb{R}$, the following identity holds
\[
\int_X\left\lvert\frac{1}{\det\omega}\partial_i\left(v^i\det\omega\right)-s\,v^iT_i\right\rvert^2
=\int_X F^1_{i\bar{j}}\,v^i\bar{v}^j
+\int_X\left(\partial_{\bar{j}}v^i+s\,v^i\bar{T}_j\right)\left(\partial_i\bar{v}^j+s\,\bar{v}^jT_i\right),
\]
where $F^1_{i\bar{j}}$ are the components of the first Gauduchon-Ricci curvature of $\nabla^s$.
\end{lemma}
\begin{proof}
By direct calculation and \eqref{11293}, we have
\begin{align*}
&\mathrel{\phantom{=}}
-\partial_{\bar{j}}\left(\frac{1}{\det\omega}\partial_i\left(v^i\det\omega\right)-s\,v^iT_i\right)
-s\,\bar{T}_j\left(\frac{1}{\det\omega}\partial_i\left(v^i\det\omega\right)-s\,v^iT_i\right)\\
&=\left(R_{i\bar{j}}+s\left(\nabla_{\bar{j}}T_i+\nabla_i\bar{T}_j\right)\right)v^i
-\left(\partial_i+\partial_i\log\det\omega-s\,T_i\right)\left(\partial_{\bar{j}}v^i+s\,v^i\bar{T}_j\right)\\
&=F^1_{i\bar{j}}\,v^i-\frac{1}{\det\omega}\partial_i\left(\left(\partial_{\bar{j}}v^i+s\,v^i\bar{T}_j\right)\det\omega\right)
+s\,T_i\left(\partial_{\bar{j}}v^i+s\,v^i\bar{T}_j\right).
\end{align*}
Integration by parts yields
\[
\begin{split}
\int_X\left\lvert\frac{1}{\det\omega}\partial_i\left(v^i\det\omega\right)-s\,v^iT_i\right\rvert^2
&=-\int_X\bar{v}^j\partial_{\bar{j}}\left(\frac{1}{\det\omega}\partial_i\left(v^i\det\omega\right)-s\,v^iT_i\right)\\
& \quad
-\int_Xs\,\bar{v}^j\bar{T}_j\left(\frac{1}{\det\omega}\partial_i\left(v^i\det\omega\right)-s\,v^iT_i\right).
\end{split}
\]

Combining the above two identities and integrating by parts once more, we obtain the desired identity.
\end{proof}

\section{Proofs of Theorems \ref{12121}, \ref{12136} and Proposition \ref{12141}}\label{11073}
In this sextion, we apply the weighted estimate to the K\"ahler metric defined by the Ricci form \cite[formula (1)]{FHS}. We then prove strictness for non-K\"ahler Gauduchon metrics on surfaces and construct Hopf examples showing the limitations of curvature bounds alone.

Let $(X, \omega)$ be a compact connected Hermitian manifold. For every $\xi=\xi_i\,\mathrm{d}z^i\in\mathcal{A}^{1,0}(X)$, denote the corresponding (1,0)-vector field with respect to $\omega$ by
\begin{equation}\label{12159}
v=v^i\frac{\partial}{\partial z^i}
=\xi^{\#}=g^{i\bar{j}}\bar{\xi}_j\frac{\partial}{\partial z^i}.
\end{equation}

For completeness, we give a proof of the following lemma in local holomorphic coordinates based on the weighted Weitzenb\"ock formula \cite[formula (1)]{FHS}.

\begin{lemma}\label{12131}
Let $(X, \omega)$ be a compact connected Hermitian manifold. If $\rho_{\nabla}>0$, then for every $u\in\mathcal{A}^{0}_{\mathbb{C}}(X)$ with $\int_{X}u\,\tfrac{\omega^{n}}{n!}=0$, the following inequality holds
\begin{equation}\label{12132}
\int_X\mid\!u\!\mid^2\frac{\omega^{n}}{n!}
\leq\int_X\mid\!\bar{\partial}u\!\mid_{\rho_{\nabla}}^2\frac{\omega^{n}}{n!}.
\end{equation}
\end{lemma}
\begin{proof}
Since $\rho_{\nabla}$ is a positive $\mathrm{d}$-closed (1,1)-form, it defines a K\"ahler metric
\[
\tilde{\omega}=\sqrt{-1}\,\tilde{g}_{i\bar{j}}\,\mathrm{d}z^{i}\wedge\mathrm{d}\bar{z}^{j},
\]
where $\tilde{g}_{i\bar{j}}=R_{i\bar{j}}$.

For $f\in\mathcal{A}^{0}_{\mathbb{C}}(X)$, set
\[
\mathcal{P}(f)=-\sqrt{-1}\Lambda_{\tilde{\omega}}\left(\partial\log\frac{\det\omega}{\det\tilde{\omega}}\wedge\bar{\partial}f+\partial\bar{\partial}f\right).
\]
Since $\tilde{\omega}$ is K\"ahler, we get
\begin{equation}\label{12133}
\mathcal{P}(f)
=-\tilde{\Delta}f-v^{k}\partial_{k}\log\frac{\det\omega}{\det\tilde{\omega}}
=-\frac{1}{\det\omega}\partial_{k}\left(v^{k}\det\omega\right),
\end{equation}
where $v=v^i\frac{\partial}{\partial z^i}$ is the (1,0)-gradient of $f$ with respect to $\tilde\omega$, given by (see \eqref{12159})
\[
v^i=\tilde g^{i\bar j}f_{\bar j},\quad
v=(\partial\bar f)^{\#_{\tilde\omega}}.
\]

In the remainder of the proof, all integrals are taken with respect to $\tfrac{\omega^n}{n!}$. By \eqref{12133}, $\mathcal P$ is elliptic. For every $f,h\in\mathcal A^0_{\mathbb C}(X)$, integration by parts gives
\[
\int_X\mathcal{P}(f)\,\bar{h}
=\int_X\tilde{g}^{k\bar{l}}f_{\bar{l}}\,\bar{h}_{\bar{k}}
=\int_X f\,\bar{\mathcal{P}}(h).
\]
In particular,
\begin{equation}\label{12134}
\int_X\mathcal{P}(f)\,\bar{f}
=\int_X\mid\!\bar{\partial}f\!\mid_{\tilde{\omega}}^2.
\end{equation}
Hence $\mathcal{P}$ is a nonnegative self-adjoint elliptic operator on $L^2(X, \omega)$ whose kernel consists of the constant functions.

Let $\lambda$ be the first positive eigenvalue of $\mathcal{P}$ and let $f$ be a corresponding eigenfunction, i.e.,
\[
\mathcal{P}(f)=\lambda f.
\]
It follows from \eqref{12134} that
\begin{equation}\label{12135}
\lambda\int_X\mid\!f\!\mid^2
=\int_X\mid\!\bar{\partial}f\!\mid_{\tilde\omega}^2.
\end{equation}
On the other hand, applying Lemma \ref{12152} to $v$ with $s=0$, we obtain from \eqref{12133} that
\[
\begin{split}
\lambda^2\int_X\mid\!f\!\mid^2
&=\int_X\mid\!\mathcal{P}(f)\!\mid^2
=\int_X R_{i\bar{j}}v^i\bar{v}^j+\int_X\partial_{\bar{j}}v^i\,\partial_i\bar{v}^j\\
&=\int_X\mid\!\bar{\partial}f\!\mid_{\tilde{\omega}}^2+\int_X\partial_{\bar{j}}v^i\,\partial_i\bar{v}^j.
\end{split}
\]
Since $\tilde{\omega}$ is K\"ahler, we have
\[
\tilde{g}_{i\bar{l}}\partial_{\bar{j}}v^i
=\tilde{\nabla}_{\bar{j}}f_{\bar{l}}
=\tilde{\nabla}_{\bar{l}}f_{\bar{j}}
=\tilde{g}_{i\bar{j}}\partial_{\bar{l}}v^i.
\]
Consequently, by \eqref{12135}, we have
\[
\lambda(\lambda-1)\int_X\mid\!f\!\mid^2
=\int_X\partial_{\bar{j}}v^i\,\partial_i\bar{v}^j
=\int_X\mid\!\tilde{\nabla}_{\bar{j}}f_{\bar{k}}\!\mid_{\tilde{\omega}}^2\,\geq0.
\]
Hence $\lambda\geq1$, with equality if and only if
$\bar{\partial}v=0$.

The variational characterization of $\lambda$ and \eqref{12134} give
\[
\int_X\mid\!u\!\mid^2
\leq\lambda\int_X\mid\!u\!\mid^2
\leq\int_X\mathcal{P}(u)\,\bar{u}
=\int_X\mid\!\bar{\partial}u\!\mid_{\tilde{\omega}}^2
\]
for every $u\in\mathcal{A}^{0}_{\mathbb{C}}(X)$ with $\int_X u=0$. This proves \eqref{12132}.
\end{proof}

\begin{proof}[Proof of Theorem \ref{12121}]
Let $(X,\omega)$ be a compact connected Hermitian manifold.

Let $u\in\mathcal{A}^{0}_{\mathbb{R}}(X)$ be a first eigenfunction of $\Delta_{\mathrm{d}}$. Then $\int_X u=0$. By \eqref{12122} and Lemma \ref{12131}, we obtain
\[
\int_X u^2
\leq\int_X\mid\!\bar{\partial}u\!\mid_{\tilde\omega}^2
\leq\frac{1}{\epsilon}\int_X\mid\!\bar{\partial}u\!\mid_{\omega}^2
=\frac{1}{2\epsilon}\int_X\mid\!\mathrm{d}u\!\mid_{\omega}^2\\
=\frac{\lambda_{1}}{2\epsilon}\int_X u^2.
\]
This proves \eqref{12123}.

Suppose that the equality in \eqref{12123} holds. Let $u\in\mathcal{A}^{0}_{\mathbb{R}}(X)\setminus\mathbb{R}$ satisfy
\[
\Delta_{\mathrm{d}}u=2\epsilon\,u.
\]
By \eqref{12122} and Lemma \ref{12131},
\[
\int_X u^2
\leq\int_X\mid\!\bar{\partial}u\!\mid_{\tilde{\omega}}^2
\leq\frac{1}{\epsilon}\int_X\mid\!\bar{\partial}u\!\mid_{\omega}^2
=\frac{1}{2\epsilon}\int_X\mid\!\mathrm{d}u\!\mid_{\omega}^2
=\int_X u^2.
\]
Equality in the first inequality implies that $u$ realizes the first positive eigenvalue of $\mathcal{P}$. Hence, by the proof of Lemma \ref{12131}, we have
\[
\mathcal{P}(u)=u,\quad \bar{\partial}\tilde{v}=0,
\]
where $\tilde v=(\partial u)^{\#_{\tilde\omega}}$, that is, $\tilde v^i=\tilde g^{i\bar j}u_{\bar j}$.

Equality in the second inequality gives
\[
\int_X\bigl(g^{i\bar j}-\epsilon\,\tilde g^{i\bar j}\bigr)
u_i u_{\bar j}=0.
\]
Since the matrix $\bigl(g^{i\bar j}-\epsilon\,\tilde g^{i\bar j}\bigr)$ is positive semidefinite, the integrand vanishes everywhere. It follows that $v^i=g^{i\bar j}u_{\bar j}=\epsilon\,\tilde v^i$. Thus $v$ is holomorphic. Since $\tilde\omega=\rho_\nabla$, we have
\[
R_{i\bar j}\,v^i
=\epsilon\,\tilde g_{i\bar j}\tilde v^i=\epsilon\,u_{\bar j},
\]
as asserted.

Conversely, subtracting a constant from $u$ if necessary, we may assume that $\int_X u=0$. Since $v$ is holomorphic, we have
\[
-\partial_{\bar{j}}
\left(\frac{1}{\det\omega}\partial_i\left(v^i\det\omega\right)\right)
=R_{i\bar{j}}\,v^i=\epsilon\,u_{\bar{j}}.
\]
Since $X$ is compact and connected, it follows that
\[
\frac{1}{\det\omega}\partial_i\left(v^i\det\omega\right)+\epsilon\,u
\]
is a constant, which vanishes by the Stokes' theorem and the normalization of $u$. Since $u$ is real, we obtain
\[
\Delta_{\mathrm{d}}u
=-\frac{1}{\det\omega}\left(\partial_i\left(v^i\det\omega\right)+\partial_{\bar{j}}\left(\bar{v}^j\det\omega\right)\right)
=2\epsilon\,u.
\]
Since $u$ is not a constant, we have $\lambda_1\leq2\epsilon$, which together with \eqref{12123} implies $\lambda_1=2\epsilon$.
\end{proof}

\begin{proof}[Proof of Theorem \ref{12136}]
Let $\omega$ be a non-K\"ahler Gauduchon metric on a compact connected complex surface $X$.

By \eqref{12144}, we have
\[
\rho_{\nabla}
=\kappa_{\nabla^{\mathrm{B}}}+2\left(\mid\!\tau\!\mid^2\omega-\sqrt{-1}\,\tau\wedge\bar{\tau}\right).
\]
Thus \eqref{12137} is equivalent to \eqref{12122}. By Theorem \ref{12121}, the estimate \eqref{12123} holds. It remains to exclude the equality case.

Suppose that equality holds in \eqref{12123}. Let $u\in\mathcal{A}^{0}_{\mathbb{R}}(X)$ be a first eigenfunction of $\Delta_{\mathrm{d}}$. By the proof of Theorem \ref{12121}, we have
\begin{align*}
\mathcal{P}(u)&=u,\quad \bar{\partial}v=0,\\
v^i:&=g^{i\bar{j}}u_{\bar{j}}=\epsilon\,\tilde{g}^{i\bar{j}}u_{\bar{j}}.
\end{align*}
Then we get
\[
0
=g_{k\bar{j}}\partial_{\bar{l}}v^k
=\nabla_{\bar{l}}u_{\bar{j}},
\]
which together with \eqref{11272} implies
\[
0=\nabla_{\bar{l}}u_{\bar{j}}-\nabla_{\bar{j}}u_{\bar{l}}
=u_{\bar{l}}\bar{T}_{j}-u_{\bar{j}}\bar{T}_{l}.
\]

It follows that
\[
0
=\tau\wedge\partial u\wedge*\left(\bar{\tau}\wedge\bar{\partial}u\right)
=\left(\mid\!\tau\!\mid^{2}\mid\!v\!\mid^{2}-\mid\!v^iT_i\!\mid^{2}\right)\frac{\omega^{2}}{2!},
\]
which implies
\begin{equation}\label{121310}
\mid\!\tau\!\mid^2\mid\!v\!\mid^2
=\mid\!v^iT_i\!\mid^{2}.
\end{equation}
By \eqref{121310} and the holomorphicity of $v$, we have
\[
0
\leq\frac12\left\lvert u_i\bar{T}_j\nabla_{\bar{l}}T_k
-u_k\bar{T}_l\nabla_{\bar{j}}T_i\right\rvert^2
=\mid\!\nabla''\tau\!\mid^2\mid\!v^iT_i\!\mid^{2}
-\mid\!g^{k\bar{l}}v^iT_k\nabla_{\bar{l}}T_i\!\mid^2,
\]
which implies
\begin{equation}\label{12139}
\mid\!g^{k\bar{l}}v^iT_k\nabla_{\bar{l}}T_i\!\mid
\leq\mid\!\nabla''\tau\!\mid\mid\!v^iT_i\!\mid
\leq C\mid\!v^iT_i\!\mid.
\end{equation}
Here $C=\max_X\mid\!\nabla''\tau\!\mid$.

Moreover, by \eqref{12133}, we have
\[
\epsilon\,u=\epsilon\,\mathcal{P}(u)
=-g^{i\bar{j}}u_{i\bar{j}}-\frac{1}{\det\omega}\partial_i\left(g^{i\bar{j}}\det\omega\right)u_{\bar{j}}
=-\Delta u-v^iT_i,
\]
which implies
\[
v^iT_i=-\Delta u-\epsilon\,u\in\mathbb{R}.
\]

For every $\delta>0$, define
\[
h=\frac{v^iT_i}{\left(\left(v^iT_i\right)^2+\delta^2\right)^{1/2}}\,u.
\]
By the definition of the torsion form and \eqref{10111}, we have
\[
\frac{1}{\det\omega}\partial_{\bar{l}}
\left(g^{k\bar{l}}T_k\det\omega\right)
=g^{k\bar{l}}\nabla_{\bar{l}}T_k+\mid\!\tau\!\mid^2=0.
\]
Integration by parts yields
\[
0=\int_X g^{k\bar{l}}T_k h_{\bar{l}}
=\int_X\frac{\left(v^iT_i\right)^2}{\left(\left(v^iT_i\right)^2+\delta^2\right)^{1/2}}
+\int_X\frac{g^{k\bar{l}}T_k\partial_{\bar{l}}\left(v^iT_i\right)}{\left(\left(v^iT_i\right)^2+\delta^2\right)^{3/2}}\,\delta^2u
\]
By \eqref{12139}, we have
\[
\left\lvert
\frac{g^{k\bar{l}}T_k\partial_{\bar{l}}\left(v^iT_i\right)}{\left(\left(v^iT_i\right)^2+\delta^2\right)^{3/2}}\,\delta^2u
\right\rvert
\leq C\mid\!u\!\mid.
\]
Letting $\delta\rightarrow0$, it follows from the dominated convergence theorem and \eqref{121310} that
\[
\int_X\mid\!\tau\!\mid\mid\!v\!\mid=0.
\]
Since $v$ is a nontrivial holomorphic vector field, its zero set has empty interior. Hence $\tau$ vanishes identically. By \eqref{06041}, we have $\partial\omega=0$, contradicting the assumption that $\omega$ is non-K\"ahler.
	
Since
\[
\mid\!\tau\!\mid^2\omega-\sqrt{-1}\,\tau\wedge\bar{\tau}\geq0,
\]
condition \eqref{12138} implies \eqref{12137} for every $c\geq0$. Finally, the optimality of $c=0$ in \eqref{12138} follows from Proposition \ref{12141}, item (3), by taking $t=1$.
\end{proof}

\begin{proof}[Proof of Proposition \ref{12141}]
Let $X$ be a compact connected complex surface.

(1) Fix $t\in\mathbb{R}$. Suppose that $X$ admits a non-K\"ahler Gauduchon metric $\omega$ with positive $\rho_{\nabla^t}$. Let $\Omega_t$ be the Ricci 2-form of the Gauduchon connection $\nabla^t$. Then
\begin{equation}\label{12162}
\Omega_t=\rho_{\nabla}+t\,\sqrt{-1}\,\mathrm{d}(\bar{\tau}-\tau).
\end{equation}
In particular,
\[
\mathrm{d}\Omega_t=0,\quad
[\Omega_t]=2\pi\,c_1(X),\quad
\Omega_t^{1,1}=\rho_{\nabla^t}>0.
\]

For every nonzero real tangent vector $v=v^i\tfrac{\partial}{\partial z^i} +\bar{v}^j\tfrac{\partial}{\partial\bar{z}^j}$, we have
\[
\Omega_t(v,Jv)
=\rho_{\nabla^t}(v,Jv)
=2\,F^1_{i\bar{j}}\,v^i\bar{v}^{j}>0.
\]
Thus $\Omega_t$ is a symplectic form taming $J$. By \cite[Theorem 1.2]{LZ}, $X$ admits a K\"ahler metric. Since $[\Omega_t]=2\pi\,c_1(X)$ is of type (1,1), \cite[Corollary 3.2]{LZ} shows that this class is K\"ahler. Hence $X$ is a del Pezzo surface.

Conversely, suppose that $X$ is a del Pezzo surface. By Yau's theorem \cite{Yau}, there exists a K\"ahler metric $\tilde{\omega}$ on $X$ with positive $\rho_{\tilde{\nabla}}$. For any fixed $t\in\mathbb{R}$, we adapt the perturbation argument of Alexandrov and Ivanov \cite[Section 5.2]{AI01} for the Bismut connection.

Let $\left(\mathcal{U},z^1,z^2\right)$ be a local holomorphic coordinate neighborhood of a point $p\in X$. Choose a real-valued cut-off function $\chi\in C_c^{\infty}\left(\mathcal{U}\right)$ such that $\chi\equiv1$ in a neighborhood of $p$. Set
\[
\zeta=\chi\,\mid\!z^1\!\mid^2\,\mathrm{d}z^2
\]
and extend $\zeta$ by zero to $X$. Then
$\zeta\in\mathcal{A}^{1,0}(X)$ and
\[
\partial\bar{\partial}\zeta
=\mathrm{d}z^1\wedge\mathrm{d}\bar{z}^1
\wedge\mathrm{d}z^2
\]
in a neighborhood of $p$. In particular, $\partial\bar{\partial}\zeta\not\equiv0$.

For $\delta\in\mathbb{R}$, set
\begin{equation}\label{12145}
\omega
=\tilde{\omega}+\delta\left(\bar{\partial}\zeta
+\partial\bar{\zeta}\right).
\end{equation}
It is easy to check that
\[
\partial\omega
=\delta\,\partial\bar{\partial}\zeta,\quad
\partial\bar{\partial}\omega=0.
\]
In particular, $\omega$ is a non-K\"ahler Gauduchon metric for every sufficiently small nonzero $\delta$.

Since $\tilde{\omega}$ is K\"ahler, we have $\rho_{\tilde{\nabla}^t}=\rho_{\tilde{\nabla}}>0$. It follows from continuity and the compactness of $X$ that $\rho_{\nabla^t}>0$ for every sufficiently small nonzero $\delta$. This proves (1).
	
(2) Suppose that $t^2+2t-1\geq0$ and $c\geq(t-1)^2$. If \eqref{12142} holds for some constant $\epsilon>0$, then we obtain from \eqref{12144} that
\[
\begin{split}
\rho_{\nabla^{1-t}}
& \geq \epsilon\,\omega+\left(t^2+2t-1\right)\left(\mid\!\tau\!\mid^2\omega-\sqrt{-1}\,\tau\wedge\bar{\tau}\right)\\
& \quad +\left(c-(t-1)^2\right)\sqrt{-1}\,\tau\wedge\bar{\tau}\\
& \geq \epsilon\,\omega.
\end{split}
\]
It follows from (1) that $X$ is a del Pezzo surface.

Conversely, suppose that $X$ is a del Pezzo surface. Let $\omega$ be the non-K\"{a}hler Gauduchon metric given by \eqref{12145}. Since $\tilde{\omega}$ is K\"ahler, we have
\[
\kappa_{\tilde{\nabla}^t}=\rho_{\tilde{\nabla}}>0,\quad \tilde{\tau}=0.
\]
By the compactness of $X$, there exists a constant $\epsilon>0$ such that
\[
\kappa_{\tilde{\nabla}^t}
\geq2\epsilon\,\tilde{\omega}.
\]
It follows from continuity that
\[
\kappa_{\nabla^t}-c\,\sqrt{-1}\,\tau\wedge\bar{\tau}
\geq\epsilon\,\omega
\]
for every sufficiently small nonzero $\delta$. This proves (2).
	
(3) Fix $t\in\mathbb{R}$ and $c<(t-1)^2$. For every positive integer $m$, consider the scalar Hopf surface
\[
X_m=\left(\mathbb{C}^2\setminus\{0\}\right)/\left\langle z\mapsto e^m z\right\rangle.
\]
For every $\alpha>0$, consider
\begin{equation}\label{12143}
\omega=\omega(m)
=\sqrt{-1}\,\partial\bar{\partial}\log\mid\!z\!\mid^2
+\alpha\,\sqrt{-1}\,\partial\log\mid\!z\!\mid^2\wedge\,\bar{\partial}\log\mid\!z\!\mid^2.
\end{equation}
The right-hand side of \eqref{12143} is invariant under positive dilations and hence descends to a Hermitian metric on $X_m$. Direct calculation gives
\[
\partial\omega=-\alpha\,\partial\log\mid\!z\!\mid^2\wedge\,\omega, \quad
\partial\bar{\partial}\omega=0.
\]
Hence $\omega$ is a non-K\"ahler Gauduchon metric. Moreover, we have
\begin{align*}
\tau
&=-\alpha\,\partial\log\mid\!z\!\mid^2,\quad \mid\!\tau\!\mid^2=\alpha,\\
\mid\!\tau\!\mid^2\omega
&-\sqrt{-1}\,\tau\wedge\bar{\tau}=\alpha\,\sqrt{-1}\,\partial\bar{\partial}\log\mid\!z\!\mid^2.
\end{align*}

Since $\det\omega=\tfrac{\alpha}{\mid z\mid^4}$, we obtain from \eqref{11293} that
\[
\rho_{\nabla^{1-t}}
=2\left((t-1)\alpha+1\right)\,\sqrt{-1}\,\partial\bar{\partial}\log\mid\!z\!\mid^2.
\]
Consequently, by \eqref{12144}, we have
\[
\begin{split}
\kappa_{\nabla^t}
&=\left(-\left(t^2+1\right)\alpha+2\right)\,\sqrt{-1}\,\partial\bar{\partial}\log\mid\!z\!\mid^2\\
& \quad +(t-1)^2\alpha^2\,\sqrt{-1}\,\partial\log\mid\!z\!\mid^2\wedge\,\bar{\partial}\log\mid\!z\!\mid^2.
\end{split}
\]
Taking $\alpha=\tfrac{1}{t^2+1}$ yields
\[
\kappa_{\nabla^t}-c\,\sqrt{-1}\,\tau\wedge\bar{\tau}
\geq\min\left\{1,\,\frac{(t-1)^2-c}{t^2+1}\right\}\omega.
\]
Thus \eqref{12142} holds with
\[
\epsilon=\min\left\{1,\,\frac{(t-1)^2-c}{t^2+1}\right\}>0,
\]
which is independent of $m$.

On the other hand, the function
\[
u=\cos\left(\frac{2\pi}{m}\log\mid\!z\!\mid\right)
\]
is well defined on $X_m$. Since $\omega$ is invariant under positive dilations, the transformations $z\mapsto e^{m/2}z$ and $z\mapsto e^{m/4}z$ induce isometries of $\left(X_m,\omega\right)$. Hence
\[
\int_{X_m}u=0,\quad
\int_{X_m}\sin^2\left(\frac{2\pi}{m}\log\mid\!z\!\mid\right)=\int_{X_m}u^2.
\]
Since $\left\lvert\mathrm{d}\log\mid\!z\!\mid\right\rvert^2=\frac{1}{2\alpha}$, we have
\[
\int_{X_m}\mid\!\mathrm{d}u\!\mid^2
=\frac{2\pi^2}{m^2\alpha}\int_{X_m}u^2.
\]
It follows from the variational characterization of $\lambda_1$ that
\[
\lambda_1\left(X_m,\omega\right)
\leq\frac{2\pi^2}{m^2}\left(t^2+1\right),
\]
which implies
\[
\lim_{m\rightarrow+\infty}\lambda_1\left(X_m,\omega\right)=0.
\]
This proves (3).
\end{proof}

The same family shows why the first two conditions in \eqref{12149}
do not suffice. For any fixed $(s,\mu)\in\mathbb R^2$, take
\[
\alpha=\frac{1}{1+\mid\!2s-\mu\!\mid}
\]
in \eqref{12143}. Then \eqref{12147} gives
\[
\begin{split}
\varrho_{s,\mu}
&=\left(2-\left(2s-\mu\right)\alpha\right)\,\sqrt{-1}\,\partial\bar\partial\log\mid\!z\!\mid^2\geq0,\\
\Lambda_\omega\varrho_{s,\mu}
&=2-\frac{2s-\mu}{1+\mid\!2s-\mu\!\mid}>1.
\end{split}
\]
On the other hand, the same test function gives
\[
\lambda_1\left(X_m,\omega\right)
\leq\frac{2\pi^2}{\alpha m^2}\rightarrow0.
\]
The cyclic covers $X_m\to X_1$ preserve the local geometry. The unit Lee form and its period group are given by
\[
\frac{\tau+\bar\tau}{\mid\!\tau+\bar\tau\!\mid}
=-\sqrt{2\alpha}\,\mathrm d\log\mid\!z\!\mid,\quad
\sqrt{2\alpha}\,m\mathbb Z,
\]
respectively. The upper bound $\tfrac{2\pi^2}{\alpha m^2}$ is the first positive eigenvalue of the circle of length $\sqrt{2\alpha}\,m$.

For related uses of Lee periods and cyclic Hopf covers, see \cite[Section 4.2 and Remark 4.4]{YangHSC}.

\section{Proof of Theorem \ref{121412}}\label{12151}
In this section, we combine an integral estimate for the torsion with a Chern number identity.We then pass to a finite Hopf cover to prove parallelism for the given metric.

Let $(X,\omega)$ be a compact connected Gauduchon surface. For every $\xi=\xi_i\,\mathrm{d}z^i\in\mathcal{A}^{1,0}(X)$, denote $v=\xi^{\#}$ (see\eqref{12159}). Then for every $s\in\mathbb{R}$, we have
\[
\partial_{\bar{j}}v^i+s\,v^i\bar{T}_j
=g^{i\bar{l}}\left(\nabla_{\bar{j}}\bar{\xi}_l
+s\,\bar{\xi}_l\bar{T}_j\right).
\]
Moreover, we obtain from \eqref{11272} that
\[
\left(\nabla_k\xi_i+s\,\xi_iT_k\right)-\left(\nabla_i\xi_k+s\,\xi_kT_i\right)
=\partial_k\xi_i-\partial_i\xi_k+(s-1)\left(T_k\xi_i-T_i\xi_k\right).
\]
Consequently, we have
\[
\begin{split}
\left(\partial_{\bar{j}}v^i+s\,v^i\bar{T}_j\right)
\left(\partial_i\bar{v}^j+s\,\bar{v}^jT_i\right)
& = g^{i\bar{j}}g^{k\bar{l}}\left(\nabla_k\xi_i+s\,\xi_iT_k\right)
\left(\nabla_{\bar{j}}\bar{\xi}_l+s\,\bar{\xi}_l\bar{T}_j\right)\\
& = \mid\!\nabla_k\xi_i+s\,\xi_iT_k\!\mid^2\\
& \quad -\frac12\mid\!\left(\nabla_k\xi_i+s\,\xi_iT_k\right)-\left(\nabla_i\xi_k+s\,\xi_kT_i\right)\!\mid^2\\
& = \mid\!\nabla_k\xi_i+s\,\xi_iT_k\!\mid^2
-\mid\!\partial\xi+(s-1)\,\tau\wedge\xi\!\mid^2.
\end{split}
\]
On the other hand, by \eqref{11033}, we have
\[
\frac{1}{\det\omega}\partial_i\left(v^i\det\omega\right)-s\,v^iT_i
=g^{i\bar{j}}\left(\nabla_i\bar{\xi}_j-(s-1)\,\bar{\xi}_jT_i\right).
\]

Throughout this section, $F^1_{i\bar j}$ denotes the components of the first Ricci form of $\nabla^s$. We denote $F^1_{i\bar j}(s)$ when the connection parameter needs to be specified.

Applying Lemma \ref{12152} to $v$, we obtain
\begin{equation}\label{12154}
\begin{split}
\int_X\mid\!g^{i\bar{j}}\left(\nabla_i\bar{\xi}_j-(s-1)\,\bar{\xi}_jT_i\right)\!\mid^2
&=\int_X F^1_{i\bar{j}}\,v^i\bar{v}^j
+\int_X\mid\!\nabla_k\xi_i+s\,\xi_iT_k\!\mid^2\\
&\quad-\int_X\mid\!\partial\xi+(s-1)\,\tau\wedge\xi\!\mid^2.
\end{split}
\end{equation}
Unless otherwise specified, integrals of functions are taken with respect to $\tfrac{\omega^2}{2!}$.

By the definition of the complexified Levi-Civita connection $\nabla^{\mathrm{LC}}$ and \eqref{11034}, we have (e.g., \cite[(4.1)]{Yang})
\begin{equation}\label{11291}
\begin{split}
\nabla^{\mathrm{LC}}(\tau+\bar{\tau})
& = \nabla_{k}T_{i}\mathrm{d}z^{k}\otimes\mathrm{d}z^{i}+\nabla_{\bar{l}}\bar{T}_{j}\mathrm{d}\bar{z}^{l}\otimes\mathrm{d}\bar{z}^{j}\\
& \quad +\left(\nabla_{k}\bar{T}_{j}+\mid\!\tau\!\mid^{2}g_{k\bar{j}}-T_{k}\bar{T}_{j}\right)\mathrm{d}z^{k}\otimes\mathrm{d}\bar{z}^{j}\\
& \quad +\left(\nabla_{\bar{l}}T_{i}+\mid\!\tau\!\mid^{2}g_{i\bar{l}}-T_{i}\bar{T}_{l}\right)\mathrm{d}\bar{z}^{l}\otimes\mathrm{d}z^{i}.
\end{split}
\end{equation}

\begin{lemma}
Let $(X,\omega)$ be a compact Gauduchon surface and $v=\tau^{\#}$. For every $s>0$, the following inequality holds
\begin{equation}\label{12155}
\int_X F^1_{i\bar{j}}\,v^i\bar{v}^j
\leq\frac{s+1}{2}\int_X\mid\!\partial\tau\!\mid^2,
\end{equation}
The equality holds if and only if $\nabla^{\mathrm{LC}}(\tau+\bar{\tau})=0$.
\end{lemma}
\begin{proof}
Taking $\xi=\tau$ and $s=0$ in \eqref{12154} and using \eqref{10111}, we obtain
\[
\begin{split}
\int_X R_{i\bar{j}}\,v^i\bar{v}^j
&=\int_X\mid\!\partial\tau\!\mid^2-\int_X\mid\!\nabla_kT_i\!\mid^2\\
&=\frac12\int_X\mid\!\partial\tau\!\mid^2-\frac14\int_X\mid\!\nabla_kT_i+\nabla_iT_k\!\mid^2.
\end{split}
\]

For completeness, we derive the identities needed here for an arbitrary Gauduchon surface. Compare \cite[(3.11) and (4.6)]{Yang}.

By \eqref{10111}, we have
\[
g^{i\bar{j}}\nabla_{\bar{j}}T_i
=g^{i\bar{j}}\nabla_i\bar{T}_j
=-\mid\!\tau\!\mid^2.
\]
In particular, the (1,1)-part of $\mathrm{d}(\tau+\bar{\tau})$ is primitive and hence anti-self-dual. By the Stokes' theorem, we obtain
\[
\begin{split}
0&=\int_X\mathrm{d}\tau\wedge\mathrm{d}\bar{\tau}
=\int_X\left(\mid\!\partial\tau\!\mid^2
+\mid\!\tau\!\mid^4-\mid\!\nabla''\tau\!\mid^2\right),\\
0&=\int_X\mathrm{d}(\tau+\bar{\tau})
\wedge\mathrm{d}(\tau+\bar{\tau})
=2\int_X\mid\!\partial\tau\!\mid^2-\int_X\mid\!\nabla_{\bar{j}}T_i-\nabla_i\bar{T}_j\!\mid^2,
\end{split}
\]
which implies
\[
\begin{split}
\int_X2\operatorname{Re}\left(\nabla_{\bar{j}}T_i\,v^i\bar{v}^j\right)
&=\int_X\mid\!\partial\tau\!\mid^2-\int_X\left\lvert\nabla_{\bar{j}}T_i+\mid\!\tau\!\mid^2g_{i\bar{j}}-T_i\bar{T}_j\right\rvert^2\\
&=\frac12\int_X\mid\!\partial\tau\!\mid^2-\frac14\int_X\left\lvert\nabla_{\bar{j}}T_i+\nabla_i\bar{T}_j+2\mid\!\tau\!\mid^2g_{i\bar{j}}-2\,T_i\bar{T}_j\right\rvert^2\\
&\leq\frac12\int_X\mid\!\partial\tau\!\mid^2.
\end{split}
\]
Here the equality holds if and only if
\begin{equation}\label{121510}
\nabla_{\bar{j}}T_i+\nabla_i\bar{T}_j
=-2\mid\!\tau\!\mid^2g_{i\bar{j}}+2\,T_i\bar{T}_j.
\end{equation}
Combining the above identities with \eqref{11293}, we obtain
\[
\begin{split}
\int_X F^1_{i\bar{j}}\,v^i\bar{v}^j
&=\frac{s+1}{2}\int_X\mid\!\partial\tau\!\mid^2-\frac14\int_X\mid\!\nabla_kT_i+\nabla_iT_k\!\mid^2\\
&\quad-\frac{s}{4}\int_X\left\lvert\nabla_{\bar{j}}T_i+\nabla_i\bar{T}_j+2\mid\!\tau\!\mid^2g_{i\bar{j}}-2T_i\bar{T}_j\right\rvert^2\\
&\leq\frac{s+1}{2}\int_X\mid\!\partial\tau\!\mid^2,
\end{split}
\]
This proves \eqref{12155}. Since $s>0$, equality holds if and only if \eqref{121510} holds and
\begin{equation}\label{121511}
\nabla_kT_i+\nabla_iT_k=0.
\end{equation}

If the equality in \eqref{12155} holds, we obtain from \eqref{121510} that
\[
2\operatorname{Re}\left(\nabla_{\bar{j}}T_iv^i\bar{v}^j\right)=0,
\]
which implies
\[
0=\int_X2\operatorname{Re}\left(\nabla_{\bar{j}}T_iv^i\bar{v}^j\right)
=\frac12\int_X\mid\!\partial\tau\!\mid^2.
\]
Thus we get
\[
0=\partial_kT_i-\partial_iT_k, \quad
0=\nabla_{\bar j}T_i+\mid\!\tau\!\mid^2g_{i\bar j}-T_i\bar T_j.
\]
We obtain from \eqref{11272} and \eqref{121511} that $\nabla_kT_i=0$, which together with \eqref{11291} implies $\nabla^{\mathrm{LC}}(\tau+\bar\tau)=0$.

Conversely, if $\nabla^{\mathrm{LC}}(\tau+\bar{\tau})=0$, then both \eqref{121510} and \eqref{121511} follow from \eqref{11291}. Hence the equality in \eqref{12155} holds.
\end{proof}

The following lemma generalizes the Chern number identity established in \cite[Theorem 1.4]{Yang} for 2-Gauduchon-Einstein metrics.

\begin{lemma}
Let $(X,\omega)$ be a compact Hermitian surface and let $v=\tau^{\#}$. For every $(s,\mu)\in\mathbb{R}^2$, the following identity holds
\begin{equation}\label{12161}
4\pi^2\,c_1(X)^2
=\int_X\varrho_{s,\mu}\wedge\varrho_{s,\mu}-2\mu\int_X F^1_{i\bar{j}}\,v^i\bar{v}^j
+2s^2\int_X\mid\!\partial\tau\!\mid^2.
\end{equation}
\end{lemma}
\begin{proof}
Let $\Omega_s$ denote the Ricci $2$-form of $\nabla^s$. By \eqref{12147} and \eqref{12162}, we have
\[
\begin{split}
\Omega_s\wedge\Omega_s
&=\left(\varrho_{s,\mu}-\mu\left(\mid\!\tau\!\mid^2\omega-\sqrt{-1}\,\tau\wedge\bar{\tau}\right)+s\,\sqrt{-1}\left(\bar{\partial}\bar{\tau}-\partial\tau\right)\right)^2\\
&=\varrho_{s,\mu}\wedge\varrho_{s,\mu}-2\mu\,\rho_{\nabla^s}\wedge\left(\mid\!\tau\!\mid^2\omega-\sqrt{-1}\,\tau\wedge\bar{\tau}\right)+2s^2\,\partial\tau\wedge\bar{\partial}\bar{\tau}\\
&=\varrho_{s,\mu}\wedge\varrho_{s,\mu}+2\left(-\mu\,F^1_{i\bar{j}}\,v^i\bar{v}^j+s^2\mid\!\partial\tau\!\mid^2\right)\frac{\omega^2}{2!}.
\end{split}
\]
Since $[\Omega_s]=2\pi\,c_1(X)$, integrating the above identity over $X$ gives \eqref{12161}.
\end{proof}
\begin{remark}
On a Gauduchon surface, we obtain from \eqref{12144} that
\[
\varrho_{1-t,-2t^2}=\kappa_{\nabla^t}-(t-1)^2\mid\!\tau\!\mid^2\omega.
\]
Consequently, if $\kappa_{\nabla^t}=u\omega$ for some $u\in\mathcal{A}^0_{\mathbb{R}}(X)$, then taking $s=1-t$ and $\mu=-2t^2$ in \eqref{12161} recovers \cite[Theorem 1.4]{Yang}.
\end{remark}

Let $\omega$ be a Gauduchon metric on a compact connected complex surface $X$ admitting no K\"ahler metrics. We first record an observation valid whenever $\varrho_{s,\mu}\geq0$ and $2s-\mu>0$, including the case $s=0$ and $\mu<0$. Since $\tau\not\equiv0$, it follows from \eqref{12147}, \eqref{10111} and \eqref{11293} that
\begin{equation}\label{12164}
-2\pi\deg_\omega K_X
=\int_X\rho_\nabla\wedge\omega
=\int_X\Lambda_\omega\varrho_{s,\mu}+(2s-\mu)\int_X\mid\!\tau\!\mid^2>0.
\end{equation}
By the Poincar\'e-Lelong formula and the Gauduchon condition, a holomorphic line bundle admitting a nonzero holomorphic section has nonnegative degree. Hence $H^0(X,K_X^m)=0$ for every positive integer $m$. The Enriques-Kodaira classification then places $X$ in class VII. In particular,
\[
b_1(X)=1,\quad c_1(X)^2=-b_2(X)\leq0.
\]

\begin{lemma}\label{12163}
Let $\omega$ be a Gauduchon metric on a compact connected complex surface $X$ admitting no K\"ahler metrics. Fix $(s,\mu)\in\left(\mathbb{R}\setminus\{0\}\right)\times\mathbb{R}$ satisfying \eqref{12165}. Suppose $\varrho_{s,\mu}\geq0$. Then
\[
\rho_{\nabla^s}=\Omega_s, \quad c_1(X)^2=0, \quad \mathrm{d}(\tau+\bar{\tau})=0.
\]
Moreover, the following hold.
\begin{enumerate}
\item If $s>0$, then $\omega$ is Vaisman and
\[
\rho_\nabla\geq(2s-\mu)\left(\mid\!\tau\!\mid^2\omega-\sqrt{-1}\,\tau\wedge\bar{\tau}\right).
\]

\item If $s<0$, then
\[
\rho_{\nabla^s}\geq-\mu\left(\mid\!\tau\!\mid^2\omega-\sqrt{-1}\,\tau\wedge\bar{\tau}\right).
\]
\end{enumerate}
\end{lemma}
\begin{proof}
Let $v=\tau^\#$. We obtain from \eqref{12165} that $2s-\mu>0$, then the preceding argument gives $c_1(X)^2\leq0$.

(1) Suppose $s>0$. Since $\mu\leq\frac{2s^2}{s+1}$, we have
\[
\varrho_{s,\,\frac{2s^2}{s+1}}
=\varrho_{s,\mu}+\left(\frac{2s^2}{s+1}-\mu\right)\left(\mid\!\tau\!\mid^2\omega-\sqrt{-1}\,\tau\wedge\bar{\tau}\right)
\geq0.
\]
Taking $\mu=\frac{2s^2}{s+1}$ in \eqref{12161}, we obtain from \eqref{12155} that
\[
0\geq4\pi^2\,c_1(X)^2
=\int_X\varrho_{s,\,\frac{2s^2}{s+1}}\wedge\varrho_{s,\,\frac{2s^2}{s+1}}+\frac{4s^2}{s+1}\left(\frac{s+1}{2}\int_X\mid\!\partial\tau\!\mid^2-\int_XF^1_{i\bar{j}}\,v^i\bar{v}^j\right)\geq0,
\]
which implies $c_1(X)^2=0$.
	
Since $\frac{2s^2}{s+1}>0$, equality holds in \eqref{12155}, which implies $\nabla^{\mathrm{LC}}(\tau+\bar{\tau})=0$. In particular, $\mathrm{d}(\tau+\bar{\tau})=0$. Since $X$ admits no K\"ahler metric, $\tau\not\equiv0$. Hence $\omega$ is Vaisman. Moreover, by \eqref{11293} and \eqref{121510}, we have
\[
\begin{split}
\rho_{\nabla}
&=\rho_{\nabla^s}+2s\left(\mid\!\tau\!\mid^2\omega-\sqrt{-1}\,\tau\wedge\bar{\tau}\right)\\
&=\varrho_{s,\mu}+(2s-\mu)\left(\mid\!\tau\!\mid^2\omega-\sqrt{-1}\,\tau\wedge\bar{\tau}\right)\\
&\geq(2s-\mu)\left(\mid\!\tau\!\mid^2\omega-\sqrt{-1}\,\tau\wedge\bar{\tau}\right).
\end{split}
\]
	
(2) Suppose that $s<0$. Since $\mu<2s<0$, we have
\[
\rho_{\nabla^s}
=\varrho_{s,\mu}-\mu\left(\mid\!\tau\!\mid^2\omega-\sqrt{-1}\,\tau\wedge\bar{\tau}\right)
\geq-\mu\left(\mid\!\tau\!\mid^2\omega-\sqrt{-1}\,\tau\wedge\bar{\tau}\right)
\geq0.
\]
Taking $\mu=0$ in \eqref{12161} yields
\[
0\geq4\pi^2\,c_1(X)^2
=\int_X\rho_{\nabla^s}\wedge\rho_{\nabla^s}+2s^2\int_X\mid\!\partial\tau\!\mid^2
\geq0,
\]
which implies $c_1(X)^2=0$ and $\partial\tau=0$.
	
In both cases, we have
\[
c_1(X)^2=0, \quad \partial\tau=0.
\]
It follows from \eqref{12162} that
\[
\Omega_s
=\rho_{\nabla^s}+s\,\sqrt{-1}\left(\bar{\partial}\bar{\tau}-\partial\tau\right)
=\rho_{\nabla^s}.
\]
Moreover, $\mathrm{d}(\tau+\bar{\tau})$ is a real (1,1)-form.
	
By \eqref{06041} for $n=2$, we have
\[
\mathrm{d}(\tau+\bar{\tau})\wedge\omega=\mathrm{d}^2\omega=0.
\]
Thus $\mathrm{d}(\tau+\bar{\tau})$ is primitive and hence anti-self-dual. By the Stokes' theorem, we have
\[
\int_X\mid\!\mathrm{d}(\tau+\bar{\tau})\!\mid^2
=-\int_X\mathrm{d}(\tau+\bar{\tau})
\wedge\mathrm{d}(\tau+\bar{\tau})=0.
\]
Consequently, $\mathrm{d}(\tau+\bar{\tau})=0$.
\end{proof}

To treat the case $s<0$, we first determine the complex structure of $X$.

\begin{corollary}\label{12169}
Let $\omega$ be a Gauduchon metric on a compact connected complex surface $X$ admitting no K\"ahler metrics. Fix $(s,\mu)\in\left(\mathbb{R}\setminus\{0\}\right)\times\mathbb{R}$ satisfying \eqref{12165}. If $\varrho_{s,\mu}\geq0$, then $b_1(X)=1$ and $X$ admits a finite unramified holomorphic cover by a diagonal primary Hopf surface.
\end{corollary}
\begin{proof}
By \eqref{12165}, we have $2s-\mu>0$. The argument leading to \eqref{12164} shows that $X$ is of class VII and $b_1(X)=1$. Lemma \ref{12163} now gives $b_2(X)=-c_1(X)^2=0$. In particular, $X$ is minimal.
	
By \cite[Theorem 1.1]{Tel05}, $X$ is either a Hopf surface or an Inoue surface. In the latter case $K_X$ is pseudo-effective \cite[Remark 4.2]{Tel}, so $\deg_\omega K_X\geq0$, contradicting \eqref{12164}. Hence $X$ is a Hopf surface.
	
Since $\tau\not\equiv0$, we have
\[
\mid\!\tau\!\mid^2\omega
-\sqrt{-1}\,\tau\wedge\bar{\tau}\geq0,\quad
\Lambda_\omega\left(\mid\!\tau\!\mid^2\omega
-\sqrt{-1}\,\tau\wedge\bar{\tau}\right)
=\mid\!\tau\!\mid^2\not\equiv0.
\]
Set $\Phi=\rho_\nabla$ for $s>0$, and $\Phi=\rho_{\nabla^s}$ for $s<0$. It follows from \eqref{12165} and Lemma \ref{12163} that $\Phi$ is a smooth closed semipositive (1,1)-form which is not identically zero.
	
Let $\pi:\tilde{X}\rightarrow X$ be a finite unramified holomorphic covering of $X$ by a primary Hopf surface $\tilde{X}$. Since $b_2(\tilde{X})=0$, the smooth closed semipositive (1,1)-form $\pi^*\Phi$ is exact.

Suppose that $\tilde{X}$ is nondiagonal. Then $\tilde{X}$ is a non-elliptic Hopf surface of class 0. By \cite[Proposition 3.6 (1)]{CT2}, every nonzero exact positive (1,1)-current on $\tilde{X}$ is a positive multiple of the current of integration along its unique elliptic curve. This contradicts the smoothness and nontriviality of $\pi^*\Phi$. Hence $\tilde{X}$ is diagonal.
\end{proof}

By Lemma \ref{12163}, the Lee form is closed. To prove that
$\omega$ is Vaisman when $s<0$, it remains to show that the
metric dual of the Lee form is Killing.

\begin{lemma}\label{121613}
Let $\omega$ be a Gauduchon metric on a compact connected complex surface $X$ admitting no K\"ahler metrics. If $\varrho_{s,\mu}\geq0$ for some $\mu<2s<0$, then $\omega$ is Vaisman.
\end{lemma}
\begin{proof}
By Corollary \ref{12169}, it suffices to prove the assertion on a finite unramified holomorphic cover of $X$ by a diagonal primary Hopf surface.

We use the same notation for the lifted tensors. Unless otherwise specified, all norms and metric duals are taken with respect to $\omega$.
	
By \cite[Theorem 1]{GO}, there exists a Vaisman metric
\[
\omega_0=\sqrt{-1}\,g_{0,i\bar{j}}
\,\mathrm{d}z^i\wedge\mathrm{d}\bar{z}^j
\]
on this cover. Let $\nabla^{\omega_0}$ and $\tau_0$ denote its Chern connection and torsion (1,0)-form, respectively.

Since $\omega_0$ is Vaisman, $\mid\!\tau_0\!\mid_{\omega_0}$ is a positive constant. By \eqref{11291}, we have
\[
\nabla_k^{\omega_0}T_{0,i}=0,\quad
\nabla_{\bar{j}}^{\omega_0}T_{0,i}
=T_{0,i}\bar{T}_{0,j}-\mid\!\tau_0\!\mid_{\omega_0}^2g_{0,i\bar{j}}.
\]

Set
\[
\begin{split}
\xi&=\frac{\tau_0}{\sqrt{2}\mid\!\tau_0\!\mid_{\omega_0}},\quad v=\xi^{\#_{\omega_0}},\\
\hat{\omega}_0&=\omega_0-2\sqrt{-1}\,\xi\wedge\bar{\xi}.
\end{split}
\]
Then
\[
\partial_{\bar{j}}v^i
=g_0^{i\bar{l}}\nabla_{\bar{j}}^{\omega_0}\bar{\xi}_l=0,\quad
\mid\!v\!\mid_{\omega_0}^2=\frac12.
\]
In particular, $v$ is a nowhere vanishing holomorphic
vector field. Moreover,
\[
\sqrt{-1}\,\mathrm{d}\tau_0
=\mid\!\tau_0\!\mid_{\omega_0}^2\omega_0-\sqrt{-1}\,\tau_0\wedge\bar{\tau}_0
=\mid\!\tau_0\!\mid_{\omega_0}^2\hat{\omega}_0.
\]
Thus $\hat{\omega}_0$ is an exact semipositive (1,1)-form of rank one.

By \eqref{06041} and Cartan's formula, we have
\[
\mathcal{L}_v\omega_0
=\mathrm{d}\left(\iota_v\omega_0\right)+\iota_v\left(\mathrm{d}\omega_0\right)
=\frac{\sqrt{-1}}{\sqrt{2}\mid\!\tau_0\!\mid_{\omega_0}}\mathrm{d}\left(\tau_0+\bar{\tau}_0\right)=0.
\]
By Lemma \ref{12163}, $\rho_{\nabla^s}$ is closed and semipositive. Since $\hat{\omega}_0$ is exact, we have
\[
0=\int_X\rho_{\nabla^s}\wedge\hat{\omega}_0
=2\int_X F^1_{i\bar{j}}\,v^i\bar{v}^j\,\frac{\omega_0^2}{2!}.
\]
Consequently,
\begin{equation}\label{12172}
0=F^1_{i\bar{j}}\,v^i\bar{v}^j
\geq-\mu\left(\mid\!\tau\!\mid^2\mid\!v\!\mid^2-\mid\!v^{i}T_{i}\!\mid^2\right)\geq0.
\end{equation}
By the equality case of the Cauchy-Schwarz inequality, we have
\begin{equation}\label{121614}
\tau^{\#}=\frac{1}{\mid\!v\!\mid^2}\left(\bar{v}^{j}\bar{T}_{j}\right)\,v.
\end{equation}
Define
\[
u=\log\frac{\det\omega}{\mid\!v\!\mid^2\det\omega_0}.
\]
Since
\[
0=\mathcal{L}_v\omega_0
=\sqrt{-1}\left(v^k\partial_kg_{0,i\bar{j}}+g_{0,k\bar{j}}\partial_iv^k\right)\mathrm{d}z^i\wedge\mathrm{d}\bar{z}^j,
\]
we have
\[
\partial_{\bar{l}}\bar{v}^l+\bar{v}^l\partial_{\bar{l}}\log\det\omega_0
=\frac{1}{\det\omega_0}\partial_{\bar{l}}\left(\bar{v}^l\det\omega_0\right)=0.
\]
Thus, by \eqref{10111} and \eqref{121614},
\[
0=\partial_{\bar{l}}\left(g^{k\bar{l}}T_k\det\omega\right)
=\partial_{\bar{l}}\left(\bar{v}^lv^iT_i\,e^u\det\omega_0\right)
=\bar{v}\left(\left(v^iT_i\right)e^u\right)\det\omega_0,
\]
which implies
\begin{equation}\label{121615}
\bar{v}\left(\left(v^iT_i\right)e^u\right)=0.
\end{equation}
	
On the other hand, by \eqref{06041} and \eqref{121614}, we have
\[
\begin{split}
\left(\iota_v\bar{\partial}\omega\right)_{\bar{l}\bar{j}}
&=-\sqrt{-1}\,v^k\left(\bar{T}_{l}g_{k\bar{j}}-\bar{T}_jg_{k\bar{l}}\right)=0,\\
\left(\iota_{\bar{v}}\partial\omega\right)_{ki}
&=\sqrt{-1}\,\bar{v}^j\left(T_k g_{i\bar{j}}-T_i g_{k\bar{j}}\right)=0.
\end{split}
\]
Since $v$ is holomorphic, we have
\[
\mathcal{L}_v\omega
=\sqrt{-1}\left(\mathcal{L}_vg\right)_{i\bar{j}}
\mathrm{d}z^i\wedge\mathrm{d}\bar{z}^j,
\]
where
\[
\left(\mathcal{L}_vg\right)_{i\bar{j}}
=v^k\partial_kg_{i\bar{j}}+g_{k\bar{j}}\partial_iv^k.
\]

Since $\mathcal{L}_v\omega_0=0$, we have
\begin{equation}\label{12174}
\begin{split}
\Lambda_\omega\left(\mathcal{L}_v\omega\right)
&=\partial_i v^i+v\left(\log\det\omega\right)
=v\left(\log\frac{\det\omega}{\det\omega_0}\right)\\
&=v\left(u+\log\mid\!v\!\mid^2\right).
\end{split}
\end{equation}
Since $\iota_v\bar{\partial}\omega=0$ and $\omega$ is Gauduchon, we obtain
\[
\partial_{\bar{l}}\left(\mathcal{L}_vg\right)_{i\bar{j}}-\partial_{\bar{j}}\left(\mathcal{L}_vg\right)_{i\bar{l}}
=\partial_i\left(v^k\left(\partial_{\bar{l}}g_{k\bar{j}}-\partial_{\bar{j}}g_{k\bar{l}}\right)\right)=0.
\]
Moreover, since $\iota_{\bar{v}}\partial\omega=0$, we have
\begin{equation}\label{12173}
\left(\mathcal{L}_vg\right)_{i\bar{j}}\bar{v}^j
=\partial_i\mid\!v\!\mid^{2}+\left(\partial_kg_{i\bar{j}}-\partial_ig_{k\bar{j}}\right)v^k\bar{v}^j
=\partial_i\mid\!v\!\mid^{2}.
\end{equation}
Consequently,
\[
\left(\mathcal{L}_{\bar{v}}\mathcal{L}_vg\right)_{i\bar{j}}
=\bar{v}^l\partial_{\bar{l}}\left(\mathcal{L}_vg\right)_{i\bar{j}}+\partial_{\bar{j}}\bar{v}^l\left(\mathcal{L}_vg\right)_{i\bar{l}}
=\partial_{\bar{j}}\left(\left(\mathcal{L}_vg\right)_{i\bar{l}}\bar{v}^l\right)
=\partial_i\partial_{\bar{j}}\mid\!v\!\mid^{2}.
\]
Since $v$ is holomorphic, we obtain from \eqref{12174} that
\[
\bar{v}\left(\Lambda_\omega(\mathcal{L}_v\omega)\right)
=-R_{i\bar{j}}\,v^i\bar{v}^j.
\]

By \eqref{11293}, \eqref{12172} and the above identities, we obtain
\[
\begin{split}
\Delta\mid\!v\!\mid^2
&=\Lambda_\omega\left(\mathcal{L}_{\bar{v}}\mathcal{L}_v\omega\right)
=\mid\!\mathcal{L}_v\omega\!\mid^2
+\bar{v}\left(\Lambda_\omega(\mathcal{L}_v\omega)\right)\\
&=\mid\!\mathcal{L}_v\omega\!\mid^2+s\cdot2\operatorname{Re}\left(\bar{v}\left(v^iT_i\right)\right).
\end{split}
\]
Moreover, by \eqref{12173},
\[
\begin{split}
\mid\!\mathcal{L}_v\omega-\partial\log\mid\!v\!\mid^{2}\wedge\,\iota_v\omega\!\mid^2
&=\left\lvert\left(\mathcal{L}_vg\right)_{i\bar{j}}-\frac{1}{\mid\!v\!\mid^{2}}v^kg_{k\bar{j}}\partial_i\mid\!v\!\mid^{2}\right\rvert^2\\
&=\mid\!\mathcal{L}_v\omega\!\mid^2-\frac{1}{\mid\!v\!\mid^{2}}\mid\partial\mid\!v\!\mid^{2}\mid^2.
\end{split}
\]
Thus
\begin{equation}\label{121616}
\mid\!v\!\mid^{2}\Delta\log\mid\!v\!\mid^{2}
=\mid\!\mathcal{L}_v\omega-\partial\log\mid\!v\!\mid^{2}\wedge\,\iota_v\omega\!\mid^2+s\cdot2\operatorname{Re}\left(\bar{v}\left(v^{i}T_{i}\right)\right).
\end{equation}
	
By \eqref{121615}, we have
\[
\bar{v}\left(v^{i}T_{i}\right)e^u=-\bar{v}\left(u\left(v^{i}T_{i}\right)e^u\right).
\]
Since $\mathcal{L}_{\bar{v}}\,\omega_0=0$, integration by parts gives
\[
\int_X\bar{v}\left(v^{i}T_{i}\right)e^u\,\frac{\omega_0^2}{2!}=0.
\]
Since
\[
\mid\!v\!\mid^2e^u\omega_0^2=\omega^2
\]
and $\omega$ is Gauduchon, integrating \eqref{121616} with respect to $e^u\,\tfrac{\omega_0^2}{2!}$ gives
\[
0=\int_X\sqrt{-1}\,\partial\bar{\partial}\log\mid\!v\!\mid^{2}\wedge\,\omega
=\int_X\mid\!\mathcal{L}_v\omega-\partial\log\mid\!v\!\mid^{2}\wedge\,\iota_v\omega\!\mid^2e^u\,\frac{\omega_0^2}{2!}.
\]
which implies
\[
\mathcal{L}_v\omega=\partial\log\mid\!v\!\mid^{2}\wedge\,\iota_v\omega.
\]
By \eqref{12174}, we get
\[
v\left(u+\log\mid\!v\!\mid^{2}\right)=v\left(\log\mid\!v\!\mid^{2}\right),
\]
which implies $v(u)=\bar{v}(u)=0$. We obtain from \eqref{121615} and \eqref{121616} that
\[
\bar{v}\left(v^{i}T_{i}\right)=0,\quad \Delta\log\mid\!v\!\mid^{2}=0.
\]
By the maximum principle, $\mid\!v\!\mid^{2}$ is constant. Consequently, $\mathcal{L}_v\omega=0$.
	
Since $\mathrm{d}(\tau+\bar{\tau})=0$ by Lemma \ref{12163}, we obtain from \eqref{06041} and Cartan's formula that
\[
0=\mathcal{L}_v\left(\mathrm{d}\omega\right)
=\mathrm{d}\left(v^{i}T_{i}\right)\wedge\omega.
\]
Since $\dim_{\mathbb{C}}X=2$, it follows that $\mathrm{d}\left(v^iT_i\right)=0$.
	
Since $v$ is holomorphic and $\mathcal{L}_v\omega=0$, it follows from \eqref{121614} and the constancy of $\mid\!v\!\mid^{2}$ and $v^{i}T_{i}$ that
\[
\left(\tau+\bar{\tau}\right)^{\#}
=\frac{1}{\mid\!v\!\mid^{2}}\left(\left(\bar{v}^{j}\bar{T}_{j}\right)\,v
+\left(v^{i}T_{i}\right)\bar{v}\right)
\]
is a Killing vector field. Since $\mathrm{d}(\tau+\bar{\tau})=0$, $\nabla^{\mathrm{LC}}(\tau+\bar{\tau})$ is both symmetric and skew-symmetric. Hence $\nabla^{\mathrm{LC}}(\tau+\bar{\tau})=0$.

The same identity holds on $X$ since the covering map is a local isometry with respect to the lifted metric. As $\tau\not\equiv0$, $\omega$ is Vaisman.
\end{proof}

\begin{proof}[Proof of Theorem \ref{121412}]
By Lemma \ref{12163} and Lemma \ref{121613}, $\omega$ is Vaisman for $s>0$ and $s<0$, respectively. The remaining assertions follow from Corollary \ref{12169}.
\end{proof}

\section{Proof of Theorem \ref{12148}}\label{12013}

In this section, we derive an integral identity for the component of the complex gradient orthogonal to the complex Lee direction.

Let $(X,\omega)$ be a compact connected Vaisman surface with $\tau\not\equiv0$. Set $v=\tau^\#$ and
\[
\hat\omega
=\omega-\frac{1}{\mid\!\tau\!\mid^2}\sqrt{-1}\,\tau\wedge\bar\tau.
\]
Since $\nabla^{\mathrm{LC}}(\tau+\bar\tau)=0$, $\mid\!\tau\!\mid^2$ is a positive constant and $\mathrm{d}(\tau+\bar\tau)=0$.

By \eqref{11291}, we have
\[
\nabla_kT_i=0,\quad
\nabla_{\bar j}T_i=T_i\bar T_j-\mid\!\tau\!\mid^2g_{i\bar j}.
\]
Consequently, we obtain from \eqref{06041} and Cartan's formula that
\begin{equation}\label{12212}
\begin{split}
\partial_{\bar j}v^i=g^{i\bar l}\nabla_{\bar j}\bar T_l&=0,\quad
\sqrt{-1}\,\mathrm{d}\tau=\mid\!\tau\!\mid^2\hat\omega,\\
\mathcal L_v\omega
=\mathrm{d}\left(\iota_v\omega\right)+\iota_v\left(\mathrm{d}\omega\right)
&=\sqrt{-1}\,\mathrm{d}\bar\tau+\mid\!\tau\!\mid^2\hat\omega=0.
\end{split}
\end{equation}
Since $v$ is holomorphic and $\mathcal L_v\omega=\mathcal L_{\bar v}\omega=0$, $v+\bar v$ and $\sqrt{-1}\,(\bar v-v)$ are commuting real holomorphic Killing vector fields. In particular, $\partial_i\left(v^i\det\omega\right)=0$, hence
\[
R_{i\bar j}\,v^i
=-\partial_{\bar j}\left(\frac{1}{\det\omega}\partial_i(v^i\det\omega)\right)=0.
\]
Since $\dim_{\mathbb C}X=2$, $\iota_v\hat\omega=0$ and $\Lambda_\omega\hat\omega=1$, we have $\rho_\nabla=K\hat\omega$ for $K=\Lambda_\omega\rho_\nabla$. By \eqref{12147} and \eqref{11293}, we get
\[
\varrho_{s,\mu}
=\left(K-(2s-\mu)\mid\!\tau\!\mid^2\right)\hat\omega.
\]

For every $u\in\mathcal A^0_{\mathbb C}(X)$, denote by $w=w^i\tfrac{\partial}{\partial z^i}$ the orthogonal projection of the (1,0)-gradient of $u$ onto the orthogonal complement of $v$, i.e.,
\[
w^i=g^{i\bar j}u_{\bar j}-\frac{1}{\mid\!\tau\!\mid^2}\bar{v}(u)v^i.
\]
Then $w^iT_i=0$. Direct calculation yields
\[
\Delta_{\mathrm d}u=-2\Delta u-(v+\bar v)(u).
\]
Since $v$ is holomorphic and $\partial_i(v^i\det\omega)=0$, we have
\[
-\frac{1}{\det\omega}\partial_i\left(w^i\det\omega\right)
=-\Delta u-\bar v(u)
+\frac{1}{\mid\!\tau\!\mid^2}g^{i\bar l}g^{k\bar j}\bar T_l T_k u_{i\bar j}.
\]
If $u$ satisfies
\begin{equation}\label{12181}
	\bar v(u)=\gamma\,u,\quad
	v(u)=-\bar\gamma\,u
\end{equation}
for some $\gamma\in\mathbb C$, then we get
\[
w^i=g^{i\bar j}u_{\bar j}-\frac{1}{\mid\!\tau\!\mid^2}\gamma\,u\,v^i,
\]
which implies
\begin{equation}\label{12182}
-\frac{1}{\det\omega}\partial_i\left(w^i\det\omega\right)
=\frac12\Delta_{\mathrm d}u-\left(\frac{1}{\mid\!\tau\!\mid^2}\mid\!\gamma\!\mid^2+\operatorname{Re}\gamma\right)u.
\end{equation}
\begin{lemma}\label{12180}
Let $(X,\omega)$ be a compact connected Vaisman surface with $\tau\not\equiv0$. For every positive eigenvalue $\lambda$ of $\Delta_{\mathrm d}$, the corresponding complex eigenspace admits an orthonormal basis of functions satisfying \eqref{12181}, where $\gamma$ may depend on the basis element.
	
Moreover, for every $\lambda$-eigenfunction $u$ satisfying \eqref{12181}, the following identity holds
\begin{equation}\label{12183}
\begin{split}
\frac{\lambda}{2}\int_X\mid\!w\!\mid^2
&=\int_X\left(K-\frac{9}{4}\mid\!\tau\!\mid^2+\frac{1}{\mid\tau\mid^2}
\left\lvert\gamma+\frac{3}{2}\mid\!\tau\!\mid^2\right\rvert^2\right)\mid\!w\!\mid^2\\
&\quad+\int_X\left\lvert
\partial_{\bar j}w^i-v^iw^kg_{k\bar j}-\frac{1}{\mid\tau\mid^2}\gamma\,w^i\bar T_j
\right\rvert^2.
\end{split}
\end{equation}
\end{lemma}
\begin{proof}
Since $v+\bar v$ and $\sqrt{-1}\,(\bar v-v)$ are commuting real Killing vector fields, they induce commuting skew-Hermitian operators on each complex eigenspace of $\Delta_{\mathrm d}$.

By simultaneous diagonalization, each such eigenspace admits an orthonormal basis of functions $u$ satisfying
\[
(v+\bar v)(u)=\sqrt{-1}\,\alpha\,u,\quad
\sqrt{-1}\,(\bar v-v)(u)=\sqrt{-1}\,\beta\,u
\]
for some $\alpha, \beta\in\mathbb R$. Taking $\gamma=\tfrac12\left(\beta+\sqrt{-1}\,\alpha\right)$ gives \eqref{12181}.

Let $u$ be any $\lambda$-eigenfunction satisfying \eqref{12181}. Since $w^i\partial_i\bar u=\mid\!w\!\mid^2$, integration by parts in \eqref{12182} gives
\begin{equation}\label{12185}
\int_X\left\lvert
\frac{1}{\det\omega}\partial_i\left(w^i\det\omega\right)
\right\rvert^2
=\left(
\frac{\lambda}{2}-\frac{1}{\mid\tau\mid^2}\mid\!\gamma\!\mid^2
-\operatorname{Re}\gamma\right)\int_X\mid\!w\!\mid^2.
\end{equation}
Since $\mathcal L_{\bar v}g=0$, we have
\[
\bar v^l\partial_{\bar l}g^{i\bar j} =g^{i\bar l}\partial_{\bar l}\bar v^j.
\]
By \eqref{12181}, $w^iT_i=0$ and the holomorphicity of $v$,
\begin{equation}\label{12186}
\begin{split}
\bar{v}^l\partial_{\bar{l}}w^i
&=g^{i\bar j}\partial_{\bar j}\left(\bar{v}^lu_{\bar{l}}\right)
-\frac{1}{\mid\!\tau\!\mid^2}\gamma\,v^i\bar{v}^lu_{\bar{l}}
=\gamma\,w^i,\\
T_i\partial_{\bar j}w^i
&=-\left(\nabla_{\bar j}T_i\right)w^i
=\left(\mid\!\tau\!\mid^2g_{i\bar j}-T_i\bar T_j\right)w^i
=\mid\!\tau\!\mid^2g_{i\bar j}w^i.
\end{split}
\end{equation}

Set
\[
A^i_{\bar j}
=\partial_{\bar j}w^i-v^iw^kg_{k\bar j}-\frac{1}{\mid\!\tau\!\mid^2}\gamma\,w^i\bar T_j.
\]
We obtain from \eqref{12186} that
\begin{equation}\label{12187}
T_iA^i_{\bar j}=0, \quad\bar{v}^jA^i_{\bar j}=0.
\end{equation}
On the other hand, by the definition of $w$, the holomorphicity of $v$ and the constancy of $\mid\!\tau\!\mid^2$, we have
\[
g_{i\bar{l}}\partial_{\bar j}w^i
=\nabla_{\bar j}u_{\bar{l}}-\frac{1}{\mid\!\tau\!\mid^2}\gamma\,u_{\bar j}\bar{T}_l.
\]
Consequently, by \eqref{11272}, we obtain
\[
g_{i\bar{l}}A^i_{\bar j}-g_{i\bar j}A^i_{\bar{l}}
=\nabla_{\bar j}u_{\bar{l}}-\nabla_{\bar{l}}u_{\bar j}-u_{\bar j}\bar{T}_l+u_{\bar{l}}\bar T_j=0,
\]
which implies
\[
A^i_{\bar j}\bar{A}^j_{\bar i}
=g_{i\bar{j}}g^{k\bar{l}}A^i_{\bar{l}}\bar{A}^{j}_{\bar{k}}
=\mid\!A^i_{\bar j}\!\mid^2.
\]
Combining the above identity with \eqref{12186} and \eqref{12187}, we get
\begin{equation}\label{12184}
\begin{split}
\mid\!A^i_{\bar j}\!\mid^2
&=A^i_{\bar j}\partial_i\bar w^j
=\partial_{\bar j}w^i\partial_i\bar w^j-g_{k\bar j}v^iw^k\partial_i\bar w^j-\frac{1}{\mid\!\tau\!\mid^2}\gamma\,w^i\bar T_j\partial_i\bar w^j\\
&=\partial_{\bar j}w^i\partial_i\bar w^j-2\operatorname{Re}\gamma\mid\!w\!\mid^2,
\end{split}
\end{equation}

Since $\rho_\nabla=K\hat\omega$ and $w^iT_i=0$, we have
\[
R_{i\bar j}w^i\bar w^j=K\mid\!w\!\mid^2.
\]
Applying Lemma \ref{12152} to $w$ with $s=0$, we obtain from \eqref{12185} and \eqref{12184} that
\[
\begin{split}
\left(\frac{\lambda}{2}-\frac{1}{\mid\tau\mid^2}\mid\!\gamma\!\mid^2
-\operatorname{Re}\gamma\right)\int_X\mid\!w\!\mid^2
&=\int_X R_{i\bar j}w^i\bar w^j+\int_X\partial_{\bar j}w^i\partial_i\bar w^j\\
&=\int_X\left(K+2\operatorname{Re}\gamma\right)\mid\!w\!\mid^2
+\int_X\mid\!A^i_{\bar j}\!\mid^2.
\end{split}
\]
Consequently,
\[
\frac{\lambda}{2}\int_X\mid\!w\!\mid^2
=\int_X\left(K+\frac{1}{\mid\tau\mid^2}\mid\!\gamma\!\mid^2
+3\operatorname{Re}\gamma\right)\mid\!w\!\mid^2
+\int_X\mid\!A^i_{\bar j}\!\mid^2,
\]
Completing the square gives \eqref{12183}.
\end{proof}

We explain the geometric meaning and necessity of the last condition in \eqref{12149}.

Suppose that $(s,\mu)$ satisfies \eqref{12165} and that the first two conditions in \eqref{12149} hold on a surface as in Theorem \ref{12148}. By Theorem \ref{121412}, the Lee form $\tau+\bar{\tau}$ is parallel and $b_1(X)=1$. In the notation of this section, we have
\[
\varrho_{s,\mu}=\left(\Lambda_\omega\varrho_{s,\mu}\right)\hat\omega,\quad
\iota_v\hat\omega=0.
\]
Thus $\varrho_{s,\mu}$ has rank one everywhere and its kernel in $T^{1,0}X$ is precisely the complex line generated by $v$.

Let $\eta$ be the harmonic representative of a generator of $H^1(X,\mathbb{Z})$. Since the Lee form spans the space of real harmonic 1-forms, $\eta$ is parallel and, after a choice of sign, we have
\[
\ell\,\eta
=\frac{1}{\mid\!\tau+\bar{\tau}\!\mid}
(\tau+\bar{\tau}),\quad
\ell=\frac{1}{\mid\!\eta\!\mid}.
\]
Since $\eta$ has period group $\mathbb{Z}$, the map
\[
F:\,X\rightarrow\mathbb{R}/\ell\,\mathbb{Z},\quad
x\mapsto\ell\int_{x_0}^{x}\eta\pmod{\ell\,\mathbb{Z}},
\]
where $x_0\in X$ is a fixed point, is well defined. Moreover, since
\[
\mathrm{d}F=\ell\,\eta,\quad
\mid\!\mathrm{d}F\!\mid^2=1,
\]
$F$ is a Riemannian submersion.

As $X$ is compact, $F$ is a proper surjective submersion and hence a fiber bundle by Ehresmann's theorem. Since the period group of $\eta$ is $\mathbb Z$, the induced homomorphism
\[
F_*:\pi_1(X)\to\pi_1\left(\mathbb R/\ell\,\mathbb Z\right)
\]
is surjective. The homotopy exact sequence of the fibration gives connected fibers. They are totally geodesic because $\mathrm dF=\ell\,\eta$ is parallel.

The unit Lee flow first returns to the same fiber at time $\ell$, although its orbits need not be closed. For this construction in the case of a cyclic Lee period group, see \cite[Section 2]{OVStructure} and \cite[Remark 2.14 and Section~3.2]{OVRank}.

Since $\mathrm dF=\ell\,\eta$ is parallel and of unit length, every smooth function $f$ on the circle satisfies
\[
\Delta_{\mathrm d}\left(f\circ F\right)=-f''\circ F.
\]
Taking
\[
f(t)=\cos\left(\frac{2\pi\,t}{\ell}\right),
\]
we obtain
\[
\Delta_{\mathrm d}\left(f\circ F\right)
=\frac{4\pi^2}{\ell^2}\left(f\circ F\right).
\]
Since $b_1(X)=1$ and $\mid\!\eta\!\mid^2$ is a constant, it follows from \eqref{12146} that
\[
\mathfrak p^2
=4\pi^2\mid\!\eta\!\mid^2
=\frac{4\pi^2}{\ell^2}.
\]
In particular, $\mathfrak p^2$ is an eigenvalue of $\Delta_{\mathrm d}$. Hence
\[
\lambda_1(X,\omega)\leq\mathfrak p^2.
\]
This proves the necessity of the last condition in \eqref{12149} for \eqref{12123}. For the use of integral harmonic 1-forms in eigenvalue estimates, see Berger \cite[Section 2]{Berger73}.

On the Hopf surfaces in Section \ref{11073}, we have
\[
\eta=-\frac{1}{m}\mathrm d\log\mid\!z\!\mid,\quad
\ell=\sqrt{2\alpha}\,m,\quad
\mathfrak p^2=\frac{2\pi^2}{\alpha\,m^2}.
\]
On the other hand, the circle $\mathbb{R}/\ell\,\mathbb{Z}$ is isometric to the Riemannian Albanese torus $\operatorname{Alb}_g(X)$ associated with the volume-normalized $L^2$ inner product on harmonic 1-forms \cite[pp. 677, 680-681]{Kasue}. Indeed, the integral harmonic lattice is generated by $\eta$ of norm $1/\ell$, so its dual lattice has spacing $\ell$.

Here $\operatorname{stsys}_1(g)=\ell$. Indeed, $F_*$ identifies the free part of $H_1(X,\mathbb Z)$ with $\mathbb Z$. A loop of degree $k$ over the circle has length at least $\mid\!k\!\mid\ell$. Conversely, follow the unit Lee flow for time $k\ell$ with $k>0$ and close the path in the initial fiber. The extra length is bounded by the intrinsic diameter of that fiber. Dividing by $k$ and passing to the limit gives the claim. See also \cite[(11.1)]{BangertKatz}.

Combining the above identities, we obtain
\begin{equation}\label{12188}
\mathfrak{p}^2
=\lambda_1\left(\operatorname{Alb}_g(X)\right)\\
=\frac{\pi^2}{\operatorname{diam}\left(\operatorname{Alb}_g(X)\right)^2}
=\frac{4\pi^2}{\operatorname{stsys}_1(g)^2}\in\operatorname{Spec}\left(\Delta_{\mathrm{d}}\right).
\end{equation}
In particular, the last condition in \eqref{12149} is equivalent to
\[
\lambda_1\left(\operatorname{Alb}_g(X)\right)\geq2\epsilon,
\]
or, equivalently,
\[
\operatorname{diam}\left(\operatorname{Alb}_g(X)\right)
\leq\frac{\pi}{\sqrt{2\epsilon}}.
\]

Under the first two conditions in \eqref{12149}, we shall prove that if $4(2s-\mu)\geq9$, every eigenfunction with eigenvalue in $(0,\,2\epsilon)$ descends to the Albanese circle.

\begin{proof}[Proof of Theorem \ref{12148}]
Let $\omega$ be a Gauduchon metric on a compact connected complex surface $X$ admitting no K\"ahler metrics.

Suppose first that $4(2s-\mu)\geq9$ and that the first two conditions in \eqref{12149} hold for some $\epsilon>0$. By Theorem \ref{121412}, $\omega$ is Vaisman. Thus
\[
K-\frac94\mid\!\tau\!\mid^2
=\Lambda_\omega\varrho_{s,\mu}
+\left(2s-\mu-\frac94\right)\mid\!\tau\!\mid^2
\geq\epsilon.
\]
Let $0<\lambda<2\epsilon$ be an eigenvalue of $\Delta_{\mathrm d}$, and let $u$ be any member of the joint orthonormal basis of its eigenspace given by Lemma \ref{12180}. Then $\bar u$ satisfies \eqref{12181} with $\gamma$ replaced by $-\gamma$. Applying \eqref{12183} to both $u$ and $\bar u$ gives $w(u)=w(\bar u)=0$. By \eqref{12182},
\[
\frac{\lambda}{2}
=\frac{1}{\mid\!\tau\!\mid^2}\mid\!\gamma\!\mid^2+\operatorname{Re}\gamma
=\frac{1}{\mid\!\tau\!\mid^2}\mid\!\gamma\!\mid^2-\operatorname{Re}\gamma,
\]
Hence $\operatorname{Re}\gamma=0$. The two vanishing projections give
\[
\bar\partial u=\frac{1}{\mid\!\tau\!\mid^2}\gamma u\bar\tau,\quad
\partial u=-\frac{1}{\mid\!\tau\!\mid^2}\bar\gamma u\tau,\quad
\mathrm du=\frac{1}{\mid\!\tau\!\mid^2}\gamma u(\tau+\bar\tau).
\]
Thus $u$ is constant on each connected fiber of $F$. Every function in the $\lambda$-eigenspace therefore descends to the circle. Since
\[
\Delta_{\mathrm d}\left(f\circ F\right)=-f''\circ F,
\]
we obtain $\lambda\geq\frac{4\pi^2}{\ell^2}=\mathfrak p^2$. Together with \eqref{12188}, we get
\[
\min\left\{\mathfrak p^2,\,2\epsilon\right\}\leq\lambda_1\leq\mathfrak p^2.
\]
The last condition in \eqref{12149} implies \eqref{12123}.

If $4(2s-\mu)>9$, then $K-\tfrac94\mid\!\tau\!\mid^2>\epsilon$ everywhere. The same argument shows that every eigenfunction with eigenvalue $2\epsilon$ also descends to the circle. Under all three conditions in \eqref{12149}, it follows that $\lambda_1=2\epsilon$ if and only if $\mathfrak p^2=2\epsilon$.

To prove necessity and treat the endpoint, suppose that $4(2s-\mu)\leq9$. By \eqref{12165}, $0<4(2s-\mu)\leq9$. Take $m=1$ and $\alpha=1/3$ in the proof of Proposition \ref{12141} (3). On the scalar Hopf surface
$X_1=\left(\mathbb{C}^2\setminus\{0\}\right)/\left\langle z\mapsto ez\right\rangle$, the Gauduchon metric
\[
\omega=\sqrt{-1}\,\partial\bar\partial\log\mid\!z\!\mid^2
+\frac{1}{3}\sqrt{-1}\,\partial\log\mid\!z\!\mid^2\wedge\,\bar\partial\log\mid\!z\!\mid^2
\]
satisfies
\[
\tau=-\frac{1}{3}\partial\log\mid\!z\!\mid^{2},\quad
\mid\!\tau\!\mid^2=\frac{1}{3},\quad
v=-z^i\frac{\partial}{\partial z^i}.
\]
Setting
\[
\epsilon=2-\frac{1}{3}(2s-\mu)\in\bigl[\frac{5}{4},\,2\bigr),
\]
we obtain
\[
\varrho_{s,\mu}
=\epsilon\,\sqrt{-1}\,\partial\bar\partial\log\mid\!z\!\mid^2\geq0,\quad
\Lambda_\omega\varrho_{s,\mu}=\epsilon.
\]
The diffeomorphism
\[
X_1\simeq\left(\mathbb R/\mathbb Z\right)\times S^3
\]
induced by
\[
z\longmapsto
\left(\log\mid\!z\!\mid\,\bmod\,\mathbb Z,\,\frac{z}{\mid\!z\!\mid}\right)
\]
shows that $b_1(X_1)=1$ and that $\mathrm d\log\mid\!z\!\mid$ represents a generator of $H^1(X_1,\mathbb Z)$. In particular, $X_1$ admits no K\"ahler metric.

By Theorem \ref{121412}, $\omega$ is Vaisman. Consequently,
\[
\mathrm d\log\mid\!z\!\mid=-\frac32(\tau+\bar\tau)
\]
is parallel and hence harmonic. It follows from \eqref{12146} that
\[
\mathfrak p^2
=4\pi^2\left\lvert\mathrm d\log\mid\!z\!\mid\right\rvert^2
=6\pi^2>2\epsilon.
\]

The function $u=\frac{1}{\mid z\mid}z^1$ descends to $X_1$ and satisfies
\[
\begin{split}
\bar v(u)&=\frac{1}{2}u,\quad
v(u)=-\frac{1}{2}u,\\
\bar\partial u
&=-\frac{1}{2}u\,\bar\partial\log\mid\!z\!\mid^2
=\frac{3}{2}u\,\bar\tau.
\end{split}
\]
Thus
\[
\gamma=\frac{1}{2}, \quad w(u)=0. 
\]
By \eqref{12182},
\[
\Delta_{\mathrm d}u
=2\left(\frac{1}{\mid\!\tau\!\mid^2}\mid\!\gamma\!\mid^2+\operatorname{Re}\gamma\right)u
=\frac{5}{2}u.
\]
It follows that
\[
\lambda_1\leq\frac52,\quad
2\epsilon-\frac52=-\frac{1}6\left(4(2s-\mu)-9\right).
\]
Thus, if $4(2s-\mu)<9$, all three conditions in \eqref{12149} hold while $\lambda_1<2\epsilon$. If $4(2s-\mu)=9$, the first part of the proof gives $\lambda_1=2\epsilon=5/2$.

At the endpoint, $\mathfrak p^2=6\pi^2>5/2=\lambda_1$ in this example. Thus the preceding characterization of equality requires the strict parameter inequality.
\end{proof}

\section{Proof of Theorem \ref{12211}}\label{12107}

In this section, for the case $s=0$, we construct construct examples violating the eigenvalue estimate.

Let $\omega$ be a Gauduchon metric on a compact connected complex surface $X$ admitting no K\"ahler metrics.

\begin{proof}[Proof of Theorem \ref{12211}]
Since $\mu<0$ and $\varrho_{0,\mu}\geq0$, we have
\[
\rho_{\nabla}
\geq-\mu\left(\mid\!\tau\!\mid^2\omega-\sqrt{-1}\,\tau\wedge\bar{\tau}\right)\geq0.
\]
The argument leading to \eqref{12164} applies with $s=0$. Thus $X$ is of class VII, $b_1(X)=1$ and
\[
-4\pi^2\,b_2(X)=4\pi^2\,c_1(X)^2=\int_X\rho_{\nabla}\wedge\rho_{\nabla}\geq0,
\]
Hence $b_2(X)=0$. Since $\rho_\nabla$ is smooth, closed, semipositive and nonzero, the classification argument in the proof of Corollary \ref{12169} gives a finite unramified holomorphic cover of $X$ by a diagonal primary Hopf surface.

The implication (1) $\Rightarrow$ (2) $\Rightarrow$ (3) is direct.

$(3)\Rightarrow(1)$. Suppose that $\partial\tau=0$. Let $v=\tau^{\#}$. Taking $\xi=\tau$ in \eqref{12154}, we obtain from \eqref{10111} that
\begin{equation}\label{12221}
s^2\int_X\mid\!\tau\!\mid^4
=\int_X F^1_{i\bar{j}}\,v^i\bar{v}^j+\int_X\mid\!\nabla_kT_i+s\,T_kT_i\!\mid^2
\end{equation}
for every $s\in\mathbb{R}$.

Taking $s=0$ in \eqref{12221}, we have
\[
0=\int_X R_{i\bar{j}}\,v^i\bar{v}^j+\int_X\mid\!\nabla_kT_i\!\mid^2.
\]
Since $\rho_{\nabla}\geq0$, we obtain $\nabla_kT_i=0$.

Taking $s=1$ in \eqref{12221}, we obtain
\[
\int_X F^1_{i\bar{j}}\,v^i\bar{v}^j=0=\int_X\mid\!\partial\tau\!\mid^2.
\]
Thus equality in \eqref{12155} holds with $s=1$, which implies $\nabla^{\mathrm{LC}}(\tau+\bar{\tau})=0$. Hence $\omega$ is Vaisman.

$(1)\Rightarrow(4)$. Suppose that $\omega$ is Vaisman. By \eqref{12147}, \eqref{11293} and \eqref{11291}, we have
\[
\varrho_{s,\,2s+\mu}=\varrho_{0,\mu}\geq0
\]
for every $s\in\mathbb{R}$, which proves (4).

$(4)\Rightarrow(1)$. Suppose that $\varrho_{s,\nu}\geq0$ for some $(s,\nu)\in\left(\mathbb{R}\setminus\{0\}\right)\times\mathbb{R}$. By \eqref{12147} and \eqref{11293}, for every $t\in(0,1)$, we have
\[
\varrho_{st,\,(1-t)\mu+t\nu}=(1-t)\,\varrho_{0,\mu}+t\,\varrho_{s,\nu}\geq0.
\]
Since $\mu<0$, for every sufficiently small $t>0$, we have
\[
(1-t)\mu+t\nu<\min\{0,\,2st\}.
\]
Thus $\left(st,\,(1-t)\mu+t\nu\right)$ satisfies \eqref{12165}. It follows from Theorem \ref{121412} that $\omega$ is Vaisman.
\end{proof}

By Theorem \ref{12211}, under $\varrho_{0,\mu}\geq0$ with $\mu<0$, the Vaisman property is equivalent to $\partial\tau=0$. We now show that $\partial\tau$ can become nonzero even when the entire family of forms $\varrho_{0,\mu}$ and their traces stay fixed.

\begin{proposition}\label{122215}
Let $\omega_0$ be a Vaisman metric on a compact connected complex surface $X$ with $b_1(X)=1$. Then there exist a constant $\delta>0$ and a smooth family of Gauduchon metrics $\{\omega_\upsilon\}_{\mid\upsilon\mid<\delta}$ through $\omega_0$ such that, for every $\mu\in\mathbb{R}$,
\begin{equation}\label{12225}
\varrho_{0,\mu}(\omega_\upsilon)=\varrho_{0,\mu}(\omega_0),\quad
\Lambda_{\omega_{\upsilon}}\varrho_{0,\mu}(\omega_\upsilon)=\Lambda_{\omega_0}\varrho_{0,\mu}(\omega_0).
\end{equation}
Moreover, for every $0<\mid\!\upsilon\!\mid<\delta$, the following statements hold
\begin{enumerate}
\item The Lee form of $\omega_{\upsilon}$ is not $\mathrm{d}$-closed.

\item The harmonic representative of a generator of $H^1(X,\mathbb{Z})$ with respect to $\omega_{\upsilon}$ has nonconstant length.
\end{enumerate}
\end{proposition}
\begin{proof}
We extend the construction on isosceles Hopf surfaces in \cite[proof of Theorem 1.5 (1)]{Yang} to compact Vaisman surfaces with $b_1=1$. We keep track of all the forms $\varrho_{0,\mu}$, their traces, and the pointwise length of the integral harmonic representative.

Denote by $\tau_0$ the Gauduchon torsion (1,0)-form of $\omega_0$. Set
\[
\zeta_0=\frac{\tau_0}{\mid\!\tau_0\!\mid_{\omega_0}},\quad
v_0=\zeta_0^{\#_{\omega_0}},\quad
\hat{\omega}=\omega_0-\sqrt{-1}\,\zeta_0\wedge\bar{\zeta}_0.
\]
Since $\omega_0$ is Vaisman, $\mid\!\tau_0\!\mid_{\omega_0}$ is a positive constant. By \eqref{12212} and the argument preceding Lemma \ref{12180}, we have
\begin{equation}\label{12226}
\begin{split}
\sqrt{-1}\,\mathrm{d}\zeta_0
&=\mid\!\tau_0\!\mid_{\omega_0}\hat{\omega},\quad
\mathrm{d}\hat{\omega}=0,\quad\bar{\partial}v_0=0,\\
\mathcal{L}_{v_0}\omega_0
&=0,\quad
\rho_{\nabla_0}=\left(\Lambda_{\omega_0}\rho_{\nabla_0}\right)\hat{\omega}.
\end{split}
\end{equation}
	
The flows of the commuting real holomorphic Killing vector fields $v_0+\bar{v}_0$ and $\sqrt{-1}\,(\bar{v}_0-v_0)$ generate a subgroup whose closure in the isometry group of $(X,\omega_0)$ is a torus. Since $b_1(X)=1$, this torus cannot act transitively on $X$, as otherwise $X$ would be diffeomorphic to a real torus. Averaging a smooth real-valued function separating two distinct orbits over this torus, we obtain a function $f\in\mathcal{A}_{\mathbb{R}}^0(X)\setminus\mathbb{R}$ satisfying
\[
v_0(f)=\bar{v}_0(f)=0.
\]
	
For every $\upsilon\in\mathbb{R}$, denote
\[
\alpha_\upsilon=e^{\upsilon\sqrt{-1}\,f},\quad
\beta_\upsilon=\frac{\int_X\alpha_\upsilon\,\omega_0^2}{\int_X\omega_0^2}.
\]
Since $\beta_0=1$, there exists a constant $\delta>0$ such that $\beta_\upsilon\neq0$ for every $\mid\!\upsilon\!\mid<\delta$.

Fix $\mid\!\upsilon\!\mid<\delta$. Since $\omega_0$ is Gauduchon and
\[
\int_X\left(1-\frac{\alpha_\upsilon}{\beta_\upsilon}\right)\omega_0^2=0,
\]
applying \cite[Lemma 3.2 (2)]{Li} to the real and imaginary parts separately, we obtain a unique function $h_\upsilon\in\mathcal{A}_{\mathbb{C}}^0(X)$ satisfying
\begin{equation}\label{12227}
\Delta_{\omega_0}h_\upsilon
=\left(1-\frac{\alpha_\upsilon}{\beta_\upsilon}\right)\mid\!\tau_0\!\mid_{\omega_0},\quad
\int_X h_\upsilon\,\omega_0^2=0,
\end{equation}
The inverse of $\Delta_{\omega_0}$ on functions of mean zero is independent of $\upsilon$. Since the right-hand side of \eqref{12227} depends smoothly on $\upsilon$, elliptic regularity gives smooth dependence of the complex-valued solution $h_\upsilon$ on $\upsilon$.	

Since the flows of $v_0+\bar{v}_0$ and $\sqrt{-1}\,(\bar{v}_0-v_0)$ are holomorphic isometries preserving $f$, the uniqueness of the solution to \eqref{12227} implies
\[
v_0(h_\upsilon)=\bar{v}_0(h_\upsilon)=0.
\]
By the holomorphicity of $v_0$, we have
\[
v_0^i\partial_i\partial_{\bar{j}}h_\upsilon=\partial_{\bar{j}}\left(v_0^i\partial_i h_\upsilon\right)=0,\quad
\bar{v}_0^j\partial_i\partial_{\bar{j}}h_\upsilon
=\partial_i\left(\bar{v}_0^j\partial_{\bar{j}}h_\upsilon\right)=0.
\]
Since $\dim_{\mathbb{C}}X=2$, $\iota_{v_0}\hat{\omega}=0$ and $\Lambda_{\omega_0}\hat{\omega}=1$, we obtain from \eqref{12227} that
\begin{equation}\label{12228}
\sqrt{-1}\,\partial\bar{\partial}h_\upsilon
=\left(\Delta_{\omega_0}h_\upsilon\right)\hat{\omega}
=\left(1-\frac{\alpha_\upsilon}{\beta_\upsilon}\right)\mid\!\tau_0\!\mid_{\omega_0}\hat{\omega}.
\end{equation}
	
Define
\begin{equation}\label{12222}
\zeta_\upsilon=\beta_\upsilon\left(\zeta_0+\partial h_\upsilon\right),\quad
\omega_\upsilon=\hat{\omega}+\sqrt{-1}\,\zeta_\upsilon\wedge\bar{\zeta}_\upsilon.
\end{equation}
Since $\hat{\omega}$ is semipositive of rank one with $\iota_{v_0}\hat{\omega}=0$ and $\zeta_\upsilon(v_0)=\beta_\upsilon\neq0$, $\omega_\upsilon$ is a Hermitian metric. Moreover, since $h_0=0$, $\{\omega_\upsilon\}_{\mid\upsilon\mid<\delta}$ is a smooth family of Hermitian metrics through $\omega_0$.
	
By \eqref{12222}, we have
\[
\iota_{v_0}\omega_\upsilon=\sqrt{-1}\,\beta_\upsilon\bar{\zeta}_\upsilon,
\]
which implies
\[
\zeta_\upsilon^{\#_{\omega_\upsilon}}
=\frac{1}{\beta_\upsilon}v_0,\quad
\mid\!\zeta_\upsilon\!\mid_{\omega_\upsilon}^2
=\Lambda_{\omega_\upsilon}\hat{\omega}=1.
\]
	
Denote by $\nabla_\upsilon$ and $\tau_\upsilon$ the Chern connection and the Gauduchon torsion (1,0)-form of $\omega_\upsilon$, respectively. Since $v_0(f)=\bar{v}_0(f)=0$ and $v_0(h_\upsilon)=0$, we have
\[
\mathrm{d}\alpha_\upsilon\wedge\hat{\omega}=0,\quad
\partial h_\upsilon\wedge\hat{\omega}=0.
\]
By \eqref{12226}, \eqref{12222} and \eqref{12228}, we obtain
\begin{equation}\label{12223}
\begin{split}
\sqrt{-1}\,\mathrm{d}\zeta_\upsilon
&=\beta_\upsilon\left(\sqrt{-1}\,\mathrm{d}\zeta_0-\sqrt{-1}\,\partial\bar{\partial}h_\upsilon\right)
=\alpha_\upsilon\mid\!\tau_0\!\mid_{\omega_0}\hat{\omega},\\
\partial\omega_\upsilon
&=\bar{\alpha}_\upsilon\mid\!\tau_0\!\mid_{\omega_0}\zeta_\upsilon\wedge\hat{\omega}
=\bar{\alpha}_\upsilon\mid\!\tau_0\!\mid_{\omega_0}\zeta_\upsilon\wedge\omega_\upsilon,\\
\omega_\upsilon^2
&=2\sqrt{-1}\,\hat{\omega}\wedge\zeta_\upsilon\wedge\bar{\zeta}_\upsilon
=\mid\!\beta_\upsilon\!\mid^2\omega_0^2.
\end{split}
\end{equation}
Since $\mathrm{d}\hat{\omega}=0$, $\hat{\omega}^2=0$ and $\mathrm{d}\bar{\alpha}_\upsilon\wedge\hat{\omega}=0$, we obtain from \eqref{12223} that $\partial\bar{\partial}\omega_\upsilon=0$. Thus $\omega_\upsilon$ is Gauduchon and, by \eqref{06041},
\[
\tau_\upsilon
=\bar{\alpha}_\upsilon\mid\!\tau_0\!\mid_{\omega_0}\zeta_\upsilon.
\]
	
Since $\mid\!\alpha_\upsilon\!\mid=1$ and $\mid\!\zeta_\upsilon\!\mid_{\omega_\upsilon}^2=1$, we have
\[
\mid\!\tau_\upsilon\!\mid_{\omega_\upsilon}^2\omega_\upsilon-\sqrt{-1}\,\tau_\upsilon\wedge\bar{\tau}_\upsilon
=\mid\!\tau_0\!\mid_{\omega_0}^2\hat{\omega}.
\]
Moreover, since $\beta_\upsilon$ is constant on $X$, we obtain from \eqref{12223} that $\rho_{\nabla_\upsilon}=\rho_{\nabla_0}$. Consequently, by \eqref{12147} and \eqref{12226}, for every $\mu\in\mathbb{R}$, we have
\[
\varrho_{0,\mu}(\omega_\upsilon)
=\left(\Lambda_{\omega_0}\rho_{\nabla_0}+\mu\mid\!\tau_0\!\mid_{\omega_0}^2\right)\hat{\omega}
=\varrho_{0,\mu}(\omega_0).
\]
Since $\Lambda_{\omega_\upsilon}\hat{\omega}=\Lambda_{\omega_0}\hat{\omega}=1$, this proves \eqref{12225}.
	
(1) Since $\partial\zeta_\upsilon=0$, $v_0(\bar{\alpha}_\upsilon)=0$ and $\zeta_\upsilon(v_0)=\beta_\upsilon$, we have
\[
\iota_{v_0}\partial\tau_\upsilon
=-\beta_\upsilon\mid\!\tau_0\!\mid_{\omega_0}\partial\bar{\alpha}_\upsilon
=\upsilon\,\bar{\alpha}_\upsilon\beta_\upsilon\mid\!\tau_0\!\mid_{\omega_0}\sqrt{-1}\,\partial f\not\equiv0
\]
for every $0<\mid\!\upsilon\!\mid<\delta$. Hence $\mathrm{d}(\tau_\upsilon+\bar{\tau}_\upsilon) \not\equiv0$. This proves (1).
	
(2) Let $\eta_0$ be the harmonic representative of a generator of $H^1(X,\mathbb{Z})$ with respect to $\omega_0$. Since $b_1(X)=1$ and $\tau_0+\bar{\tau}_0$ is parallel, there exists a nonzero real constant $c$ such that
\[
\eta_0=c\left(\zeta_0+\bar{\zeta}_0\right).
\]
Write
\[
h_\upsilon=p_\upsilon+\sqrt{-1}\,q_\upsilon,\quad
p_\upsilon,q_\upsilon\in\mathcal{A}_{\mathbb{R}}^0(X).
\]
Define
\begin{equation}\label{12224}
\eta_\upsilon
=\eta_0+c\,\mathrm{d}p_\upsilon\\
=c\left(\frac{\zeta_\upsilon}{\beta_\upsilon}+\frac{\bar{\zeta}_\upsilon}{\bar{\beta}_\upsilon}-\sqrt{-1}\left(\partial q_\upsilon-\bar{\partial}q_\upsilon\right)\right).
\end{equation}
Then $\mathrm{d}\eta_\upsilon=0$ and $[\eta_\upsilon]=[\eta_0]$.
	
Since $\partial h_\upsilon\wedge\hat{\omega}=0$, we obtain from \eqref{12222} and \eqref{12224} that
\[
*_{\omega_\upsilon}\eta_\upsilon
=c\sqrt{-1}\left(\frac{\bar{\zeta}_\upsilon}{\bar{\beta}_\upsilon}-\frac{\zeta_\upsilon}{\beta_\upsilon}\right)\wedge\hat{\omega}-c\,\mathrm{d}q_\upsilon\wedge\omega_\upsilon
=*_{\omega_0}\eta_0-c\,\mathrm{d}q_\upsilon\wedge\omega_\upsilon.
\]
Since $v_0(q_\upsilon)=\bar{v}_0(q_\upsilon)=0$, we have $\mathrm{d}q_\upsilon\wedge\hat{\omega}=0$. Thus, by the harmonicity of $\eta_0$ and \eqref{12223}, we obtain
\[
\mathrm{d}\left(*_{\omega_\upsilon}\eta_\upsilon\right)
=c\,\mathrm{d}q_\upsilon\wedge\mathrm{d}\omega_\upsilon
=c\,\mathrm{d}q_\upsilon\wedge\left(\tau_\upsilon+\bar{\tau}_\upsilon\right)\wedge\hat{\omega}=0.
\]
Hence $\eta_\upsilon$ is the harmonic representative of $[\eta_0]$ with respect to $\omega_\upsilon$.
	
Moreover, since
\[
\zeta_\upsilon^{\#_{\omega_\upsilon}}
=\frac{1}{\beta_\upsilon}v_0,\quad
v_0(q_\upsilon)=0, 
\]
we obtain from \eqref{12224} that
\[
\mid\!\eta_\upsilon\!\mid_{\omega_\upsilon}^2
=\frac{2c^2}{\mid\!\beta_\upsilon\!\mid^2}
+c^2\mid\!\mathrm{d}q_\upsilon\!\mid_{\omega_\upsilon}^2.
\]
	
Suppose that $q_\upsilon$ is a constant for some $0<\mid\!\upsilon\!\mid<\delta$. Taking the imaginary part of \eqref{12227} gives
\[
\operatorname{Im}\left(\frac{\alpha_\upsilon}{\beta_\upsilon}\right)=0.
\]
Since $X$ is connected and $\mid\!\alpha_\upsilon\!\mid=1$, it follows that $\alpha_\upsilon$ is constant, which contradicts
\[
\mathrm{d}\alpha_\upsilon
=\upsilon\,\alpha_\upsilon\sqrt{-1}\,\mathrm{d}f\not\equiv0.
\]
Thus $q_\upsilon$ is not a constant.

Since $\mathrm{d}q_\upsilon$ vanishes at a maximum point of $q_\upsilon$ and is nonzero somewhere, $\mid\!\eta_\upsilon\!\mid_{\omega_\upsilon}^2$ is not a constant. This proves (2).

In fact, for $0<\mid\!\upsilon\!\mid<\delta$, the function $\alpha_\upsilon$ is nonconstant and has modulus one. Hence $0<\mid\!\beta_\upsilon\!\mid<1$. It follows that
\[
\mid\!\eta_\upsilon\!\mid^2_{\omega_\upsilon}
\geq\frac{2c^2}{\mid\!\beta_\upsilon\!\mid^2}>2c^2=\mid\!\eta_0\!\mid^2_{\omega_0}.
\]
Since $b_1(X)=1$, averaging and using \eqref{12146} gives $\mathfrak p(X,\omega_\upsilon)^2>\mathfrak p(X,\omega_0)^2$.

In particular, since $b_1(X)=1$, no nonzero real $1$-form is parallel with respect to $\omega_\upsilon$ for $0<\mid\!\upsilon\!\mid<\delta$.
\end{proof}

We now explain why Theorem \ref{12148} excludes the Chern connection.

Suppose that $(X,\omega)$ is a compact connected Hermitian surface with $b_1(X)=1$. Let $\eta$ be the harmonic representative of a generator of $H^1(X,\mathbb{Z})$. By \eqref{12146}, we have
\[
\mathfrak{p}^2
=\frac{4\pi^2}{\int_X\omega^2}\int_X\mid\!\eta\!\mid^2\omega^2.
\]
Fix $x_0\in X$ and consider the well-defined function
\[
u(x)=\exp\left(2\pi\sqrt{-1}\int_{x_0}^x\eta\right).
\]
Since $\mathrm{d}^*\eta=0$, we have
\begin{equation}\label{12229}
\mathrm{d}u=2\pi\sqrt{-1}\,u\eta,\quad
\Delta_{\mathrm{d}}u=4\pi^2\mid\!\eta\!\mid^2u.
\end{equation}

Under the hypotheses of Theorem \ref{12148}, it follows from Theorem \ref{121412} that $\eta$ is parallel. Consequently, $\mid\!\eta\!\mid$ is a constant and
\[
\Delta_{\mathrm{d}}u=\mathfrak{p}^2u.
\]
The deformation above preserves the corrected curvature forms and their traces but makes $\mid\!\eta\!\mid$ nonconstant. The circle-valued function $u$ is then no longer an eigenfunction. On a suitable cyclic cover it has mean zero, so its Rayleigh quotient gives a strict upper bound for $\lambda_1$.

\begin{proposition}\label{122210}
For every $\mu\in\mathbb{R}$, there exist a scalar Hopf surface $X$, a Gauduchon metric $\omega$ on $X$ with nonclosed Lee form and a constant $\epsilon>0$ such that
\begin{equation}\label{122211}
\varrho_{0,\mu}\geq0,\quad
\Lambda_\omega\varrho_{0,\mu}>2\epsilon,\quad
\mathfrak{p}^2>2\epsilon,\quad
\lambda_1<2\epsilon.
\end{equation}
\end{proposition}
\begin{proof}
Fix $\mu\in\mathbb{R}$ and choose $\alpha>0$ such that $2+\mu\alpha>0$. For every $m\in\mathbb{Z}_{+}$, consider the scalar Hopf surface
\[
X_m=\left(\mathbb{C}^2\setminus\{0\}\right)/\left\langle z\mapsto e^m z\right\rangle.
\]
Since $X_m$ is diffeomorphic to $\mathbb{S}^1\times\mathbb{S}^3$, we have $b_1(X_m)=1$. In particular, $X_m$ admits no K\"ahler metrics.
	
Let $\omega_0$ be the Hermitian metric on $X_1$ given by \eqref{12143}, i.e.,
\[
\omega_0
=\sqrt{-1}\,\partial\bar{\partial}\log\mid\!z\!\mid^2+\alpha\sqrt{-1}\,\partial\log\mid\!z\!\mid^2\wedge\,\bar{\partial}\log\mid\!z\!\mid^2.
\]
By the proof of Proposition \ref{12141}, we have
\[
\tau_0=-\alpha\,\partial\log\mid\!z\!\mid^2,\quad
\mid\!\tau_0\!\mid_{\omega_0}^2=\alpha,\quad
\rho_{\nabla_0}=2\sqrt{-1}\,\partial\bar{\partial}\log\mid\!z\!\mid^2.
\]
Since the lift of the Riemannian metric associated with $\omega_0$ to $\mathbb{C}^2\setminus\{0\}$ is the product of $2\alpha\,\mathrm{d}r^2$ and a Riemannian metric on $\mathbb{S}^3$, where $r=\log\mid\!z\!\mid$, the Lee form
\[
\tau_0+\bar{\tau}_0=-2\alpha\,\mathrm{d}r
\]
is parallel. Thus $\omega_0$ is Vaisman. Moreover, by \eqref{12147},
\[
\varrho_{0,\mu}(\omega_0)
=\left(2+\mu\alpha\right)\sqrt{-1}\,\partial\bar{\partial}\log\mid\!z\!\mid^2,\quad
\Lambda_{\omega_0}\varrho_{0,\mu}(\omega_0)
=2+\mu\alpha.
\]
	
Let $\omega_\upsilon$ be a Gauduchon metric on $X_1$ given by Proposition \ref{122215} for some fixed $0<\mid\!\upsilon\!\mid<\delta$. Consider the natural $m$-sheeted holomorphic covering
\[
\pi_m:X_m\rightarrow X_1
\]
and denote
\[
\omega(m)=\pi_m^*\omega_\upsilon.
\]
Then $\omega(m)$ is a Gauduchon metric with nonclosed Lee form. By \eqref{12225}, we have
\[
\begin{split}
\varrho_{0,\mu}(\omega(m))
&=\left(2+\mu\alpha\right)\sqrt{-1}\,\partial\bar{\partial}\log\mid\!z\!\mid^2\geq0,\\
\Lambda_{\omega(m)}\varrho_{0,\mu}(\omega(m))
&=2+\mu\alpha>0.
\end{split}
\]
	
Let $\eta_\upsilon$ be the harmonic representative of a generator of $H^1(X_1,\mathbb{Z})$ with respect to $\omega_\upsilon$. Since the homomorphism
\[
(\pi_m)_*:\pi_1(X_m)\rightarrow\pi_1(X_1)
\]
is multiplication by $m$ under the natural identifications of both groups with $\mathbb{Z}$, the real 1-form
\[
\eta_m=\frac{1}{m}\pi_m^*\eta_\upsilon
\]
is the harmonic representative of a generator of $H^1(X_m,\mathbb{Z})$ with respect to $\omega(m)$. Consequently, $\mid\!\eta_m\!\mid_{\omega(m)}$ is not a constant and, by \eqref{12146},
\[
\mathfrak{p}^2\left(X_m,\omega(m)\right)
=\frac{1}{m^2}\,\mathfrak{p}^2\left(X_1,\omega_\upsilon\right).
\]
	
For every $m\geq2$, consider the well-defined function
\[
u(x)=\exp\left(2\pi\sqrt{-1}\int_{x_0}^x\eta_m\right),
\]
where $x_0\in X_m$ is a fixed point. The transformation $z\mapsto ez$ induces a deck transformation $\sigma_m$ of $\pi_m$ and hence an isometry of $(X_m,\omega(m))$. Choose the sign of $\eta_\upsilon$ so that its integral along the generator corresponding to $z\mapsto e\,z$ is one. The projection of any path from $x$ to $\sigma_m x$ represents an integer congruent to 1 modulo $m$ in $\pi_1(X_1)\simeq\mathbb Z$. Since $\eta_m=\frac{\pi_m^*\eta_\upsilon}{m}$, we obtain
\[
\int_x^{\sigma_m x}\eta_m\equiv\frac1m\pmod{\mathbb Z},\quad
u\circ\sigma_m=\exp\left(\frac{2\pi\sqrt{-1}}m\right)u.
\]
It follows that
\[
\int_{X_m}u=\int_{X_m}u\circ\sigma_m
=\exp\left(\frac{2\pi\sqrt{-1}}{m}\right)\int_{X_m}u=0.
\]
	
Since $\mid\!u\!\mid=1$, we obtain from \eqref{12229} that
\[
\frac{\int_{X_m}\mid\!\mathrm{d}u\!\mid_{\omega(m)}^2}{\int_{X_m}\mid\!u\!\mid^2}
=\frac{4\pi^2\int_{X_m}\mid\!\eta_m\!\mid_{\omega(m)}^2\,\omega(m)^2}{\int_{X_m}\omega(m)^2}=\mathfrak{p}^2\left(X_m,\omega(m)\right).
\]
On the other hand, since $\mid\!\eta_m\!\mid_{\omega(m)}$ is not a constant,
\[
\Delta_{\mathrm{d}}u=4\pi^2\mid\!\eta_m\!\mid_{\omega(m)}^2u
\]
implies that $u$ is not an eigenfunction of $\Delta_{\mathrm{d}}$. Hence, by the variational characterization of $\lambda_1$, we have
\[
\lambda_1\left(X_m,\omega(m)\right)<\mathfrak{p}^2\left(X_m,\omega(m)\right).
\]
	
By the curvature formula and the scaling of $\mathfrak p^2$ under the covering, we may fix $m\geq2$ large enough such that $\mathfrak p^2(X_m,\omega(m))<2+\mu\alpha$. The strict Rayleigh inequality now allows us to choose $\epsilon>0$ such that
\[
\lambda_1(X_m,\omega(m))<2\epsilon
<\mathfrak p^2(X_m,\omega(m))<2+\mu\alpha.
\]
This proves \eqref{122211}.
\end{proof}

For every $\mu<0$, the Gauduchon metrics constructed in Proposition \ref{122210} satisfy $\varrho_{0,\mu}\geq0$ and have nonclosed Lee forms. Thus the Vaisman conclusion of Theorem \ref{121412} fails at $s=0$.

Moreover, even when $\mu\leq-9/4$, in which case $4(2s-\mu)\geq9$ at $s=0$, the estimate \eqref{12123} fails despite the stronger curvature bound in \eqref{122211}. Hence the restriction $s\neq0$ in Theorem \ref{12148} is also essential.

\begin{remark}
The counterexamples in Proposition \ref{122210} can be chosen to have positive constant Riemannian scalar curvature for every $\mu\in\mathbb{R}$.
	
Indeed, by \cite[Lemma 3.6 and Corollary 3.7]{YangScal} and \eqref{11034}, on a compact Gauduchon surface $(X,\omega)$, the Riemannian scalar curvature $\operatorname{Scal}_g$ satisfies
\[
\operatorname{Scal}_g=2\Lambda_\omega\rho_\nabla-\mid\!\tau\!\mid^2
=2\Lambda_\omega\varrho_{0,-1/2}.
\]
For every fixed $\mu\in\mathbb{R}$, choose $\alpha>0$ in the proof of Proposition \ref{122210} such that
\[
2+\mu\alpha>0,\quad 4-\alpha>0.
\]
Since \eqref{12225} holds for all real parameters, we have
\[
\operatorname{Scal}_{g(m)}
=2\Lambda_{\omega(m)}\varrho_{0,-1/2}(\omega(m))
=4-\alpha>0,
\]
where $g(m)$ denotes the Riemannian metric associated with $\omega(m)$.
	
Consequently, even under the additional assumption of positive constant Riemannian scalar curvature, the estimate \eqref{12123} fails in general at $s=0$ for every $\mu\leq-9/4$, despite the fact that $4(2s-\mu)\geq9$.
\end{remark}

\begin{corollary}
Fix $(s,\mu)\in\mathbb R^2$. The implication from \eqref{12149} to \eqref{12123} holds for every compact connected complex surface admitting no K\"ahler metrics, every Gauduchon metric on it and every $\epsilon>0$ if and only if
\[
s\ne0,\quad 4(2s-\mu)\geq9.
\]
\end{corollary}
\begin{proof}
Suppose that $s\ne0$ and $4(2s-\mu)\geq9$. If $s>0$, then
\[
2s-\mu\geq\frac{9}{4}>\frac{2s}{s+1},
\]
and hence $\mu<\frac{2s^2}{s+1}$. If $s<0$, then $\mu<2s$. Thus \eqref{12165} holds, and Theorem \ref{12148} applies.
	
Conversely, Proposition \ref{122210} excludes $s=0$. If $4(2s-\mu)<9$, take the scalar Hopf metric \eqref{12143} with $m=1$ and $\alpha=1/3$. The product decomposition in the proof of Proposition \ref{122210} shows that this metric is Vaisman independently of \eqref{12165}. The computation in the proof of Theorem \ref{12148} gives
\[
\lambda_1\leq\frac{5}{2},\quad \mathfrak p^2=6\pi^2,\quad
\varrho_{s,\mu}=\left(2-\frac{2s-\mu}{3}\right)\hat\omega.
\]
Here $\hat\omega=\sqrt{-1}\,\partial\bar\partial\log\mid\!z\!\mid^2$ is semipositive with $\Lambda_\omega\hat\omega=1$. Taking
\[
\epsilon=\min\left\{2,\,2-\frac{2s-\mu}{3}\right\}>\frac{5}{4}
\]
gives \eqref{12149} but $\lambda_1<2\epsilon$.
\end{proof}

For the second Ricci form, replace $\varrho_{s,\mu}$ in \eqref{12149} by
\[
\kappa_{\nabla^t}-(t-1)^2\sqrt{-1}\,\tau\wedge\bar\tau.
\]
By \eqref{12144} this gives $s=1-t$, $\mu=-\left(t^2+2t-1\right)$ and $2s-\mu=t^2+1$. The same universal implication therefore holds if and only if $\mid\!t\!\mid\geq\sqrt5/2$, which already excludes $t=1$.


\begin{thebibliography}{99}
\bibitem{AI01}
B. Alexandrov and S. Ivanov, \emph{Vanishing theorems on Hermitian manifolds}, Differential Geom. Appl. \textbf{14} (2001), 251-265.
	
\bibitem{AI03}
B. Alexandrov and S. Ivanov, \emph{Weyl structures with positive Ricci tensor}, Differential Geom. Appl. \textbf{18} (2003), 343-350.
	
\bibitem{Ballmann}
W. Ballmann, \emph{Lectures on K\"ahler Manifolds}, ESI Lectures in Mathematics and Physics, European Mathematical Society, Z\"urich, 2006.
	
\bibitem{FHS}
A. Futaki, S. Honda and S. Saito, \emph{Fano-Ricci limit spaces and spectral convergence}, Asian J. Math. \textbf{21} (2017), 1015-1062.

\bibitem{BangertKatz}
V. Bangert and M. Katz, \emph{An optimal Loewner-type systolic inequality and harmonic one-forms of constant norm}, Comm. Anal. Geom. \textbf{12} (2004), 703-732.

\bibitem{Berger73}
M. Berger, \emph{Sur les premi\`eres valeurs propres des vari\'et\'es riemanniennes}, Compositio Math. \textbf{26} (1973), 129-149.

\bibitem{Bismut}
J. M. Bismut, \emph{A local index theorem for non-K\"{a}hler manifolds}, Math. Ann. \textbf{284} (1989), 681-699.

\bibitem{CT2}
I. Chiose and M. Toma, \emph{Positive currents on non-K\"ahlerian surfaces, II}, Rev. Roumaine Math. Pures Appl. \textbf{68} (2023), 19-32.

\bibitem{F1}
A. Futaki, \emph{The Ricci curvature of symplectic quotients of Fano manifolds}, Tohoku Math. J. (2) \textbf{39} (1987), 329-339.

\bibitem{F2}
A. Futaki, \emph{K\"ahler-Einstein Metrics and Integral Invariants}, Lecture Notes in Mathematics, vol. \textbf{1314}, Springer-Verlag, Berlin, 1988.

\bibitem{FMS}
A. Futaki, T. Mabuchi and Y. Sakane, \emph{Einstein-K\"ahler metrics with positive Ricci curvature}, in \emph{K\"ahler Metrics and Moduli Spaces}, Adv. Stud. Pure Math., vol. 18-II (1990), 11-83.

\bibitem{Gauduchon84}
P. Gauduchon, \emph{La 1-forme de torsion d'une vari\'{e}t\'{e} hermitienne compacte}, Math. ann. \textbf{267} (1984), 495-518.

\bibitem{Gauduchon97}
P. Gauduchon, \emph{Hermitian connections and Dirac operators}, Boll. Un. Mat. Ital. B (7) \textbf{11} (1997), no. 2, suppl., 257-288.

\bibitem{GO}
P. Gauduchon and L. Ornea, \emph{Locally conformally K\"ahler metrics on Hopf surfaces}, Ann. Inst. Fourier (Grenoble) \textbf{48} (1998), no. 4, 1107-1127.

\bibitem{GKY}
V. Guedj, B. Kolev and N. Yeganefar, \emph{A Lichnerowicz estimate for the first eigenvalue of convex domains in K\"ahler manifolds}, Anal. PDE \textbf{6} (2013), 1001-1012.

\bibitem{Kasue}
A. Kasue, \emph{Convergence of Riemannian manifolds and Albanese tori}, Osaka J. Math. \textbf{32} (1995), 677-688.

\bibitem{Kobayashi}
S. Kobayashi, \emph{Differential geometry of complex vector bundles}, Iwanami Shoten Publishers and Princeton University Press, 1987.

\bibitem{Li}
P. Li, \emph{On some applications of Gauduchon metrics}, Geom. Dedicata \textbf{213} (2021), 473-486.

\bibitem{L1}
A. Lichnerowicz, \emph{G\'eom\'etrie des groupes de transformations}, Travaux et Recherches Math\'ematiques, vol. III, Dunod, Paris, 1958.

\bibitem{L2}
A. Lichnerowicz, \emph{Isom\'etries et transformations analytiques d'une vari\'et\'e k\"ahl\'erienne compacte}, Bull. Soc. Math. France \textbf{87} (1959), 427-437.

\bibitem{LT}
M. L\"{u}bke and A. Teleman, \emph{The Kobayashi-Hitchin correspondence}, World Scientific Publishing, 1995.

\bibitem{LZ} T. J. Li and W. Y. Zhang, \emph{Comparing tamed and compatible symplectic cones and cohomological properties of almost complex manifolds}, Comm. Anal. Geom. \textbf{17} (2009), 651-683.

\bibitem{M}
Y. Matsushima, \emph{Sur la structure du groupe d'hom\'eomorphismes analytiques d'une certaine vari\'et\'e k\"ahl\'erienne}, Nagoya Math. J. \textbf{11} (1957), 145-150.

\bibitem{O}
M. Obata, \emph{Certain conditions for a Riemannian manifold to be isometric with a sphere}, J. Math. Soc. Japan \textbf{14} (1962), 333-340.

\bibitem{OVStructure}
L. Ornea and M. Verbitsky, \emph{Structure theorem for compact Vaisman manifolds},
Math. Res. Lett. \textbf{10} (2003), 799-805.

\bibitem{OVRank}
L. Ornea and M. Verbitsky, \emph{LCK rank of locally conformally K\"ahler manifolds with potential}, J. Geom. Phys. \textbf{107} (2016), 92-98.

\bibitem{SW}
M. Sherman and B. Weinkove, \emph{Local Calabi and curvature estimates for the Chern-Ricci flow}, New York J. Math. \textbf{19} (2013), 565-582.

\bibitem{Tel05}
A. Teleman, \emph{Donaldson theory on non-K\"ahlerian surfaces and class VII surfaces with $b_2=1$}, Invent. Math. \textbf{162} (2005), 493-521.

\bibitem{Tel}
A. Teleman, \emph{The pseudo-effective cone of a non-K\"ahlerian surface and applications}, Math. Ann. \textbf{335} (2006), 965-989.

\bibitem{Vaisman}
I. Vaisman, \emph{Locally conformal K\"ahler manifolds with parallel Lee form}, Rend. Mat. (6) \textbf{12} (1979), no. 2, 263-284.

\bibitem{WY25}
J. Wang and X. K. Yang, \emph{Curvatures of real connections on Hermitian manifolds}, Pacific J. Math. \textbf{337} (2025), no. 2, 365-391.

\bibitem{YangHSC}
J. M. Yang, \emph{Holomorphic sectional curvature and spectral estimates on Hermitian surfaces}, arXiv:2611.39400v1.

\bibitem{Yang}
J. M. Yang, \emph{2-Gauduchon-Einstein metrics on compact complex surfaces}, arXiv: 2612.19708v1.

\bibitem{YangScal}
X. K. Yang, \emph{Scalar curvature, Kodaira dimension and $\widehat{A}$-genus}, Math. Z. \textbf{295} (2020), 365-380.

\bibitem{Y}
K. Yano, Sur un th\'eor\`eme de M. Matsushima, Nagoya Math. J. \textbf{12} (1957), 147-150.

\bibitem{Yau}
S.-T. Yau, \emph{On the Ricci curvature of a compact K\"ahler manifold and the complex Monge-Amp\`ere equation, I}, Comm. Pure Appl. Math. \textbf{31} (1978), 339-411.

\bibitem{LZhang}
L. D. Zhang, \emph{First eigenvalue estimates on complete balanced Hermitian manifolds}, arXiv:2511.01297.
\end{thebibliography}
\end{document}